\documentclass[preprint,11pt,number,nopreprintline]{elsarticle}
\usepackage[a4paper,margin=28mm]{geometry}

\usepackage{lmodern,amssymb,amsmath,amsthm,booktabs}
\usepackage[hidelinks,pdfauthor={Liming Tang and Xiaomin Tang},pdftitle={Simple modules and Kac modules for the modular contact Lie superalgebra D(n)}]{hyperref}
\newtheorem{theorem}{Theorem}[section]
\newtheorem{lemma}[theorem]{Lemma}
\newtheorem{proposition}[theorem]{Proposition}
\newtheorem{corollary}[theorem]{Corollary}
\theoremstyle{definition}
\newtheorem{example}[theorem]{Example}
\theoremstyle{remark}
\newtheorem{remark}[theorem]{Remark}
\numberwithin{equation}{section}
\newcommand{\g}{\mathfrak g}
\newcommand{\bfr}{\mathfrak b}
\newcommand{\nfr}{\mathfrak n}
\newcommand{\afr}{\mathfrak a}
\newcommand{\pfr}{\mathfrak p}
\newcommand{\F}{\mathbb F}
\newcommand{\KK}{\mathbb{K}}
\newcommand{\ev}{\bar 0}
\newcommand{\od}{\bar 1}
\newcommand{\Hom}{\operatorname{Hom}}
\newcommand{\End}{\operatorname{End}}

\newcommand{\ad}{\operatorname{ad}}
\newcommand{\Mat}{\operatorname{Mat}}
\newcommand{\id}{\operatorname{id}}

\newcommand{\sdp}{\operatorname{sdim}}
\newcommand{\sdpair}[2]{(#1\,\vert\,#2)}
\newcommand{\U}{U_\chi}
\newcommand{\I}{I_\chi}
\newcommand{\A}{\mathcal A}
\newcommand{\B}{\mathcal B}

\newcommand{\Span}{\operatorname{span}}
\newcommand{\ideal}[1]{\langle #1\rangle}
\allowdisplaybreaks[2]
\AtBeginDocument{\lefthyphenmin=3\relax\righthyphenmin=3\relax}

\journal{Journal of Algebra}
\begin{document}
\begin{frontmatter}
\title{Simple modules and Kac modules for the modular contact Lie superalgebra $\mathcal D(n)$}
\author[hrb]{Liming Tang}
\ead{limingtang@hrbnu.edu.cn}
\author[hlj]{Xiaomin Tang\corref{cor}}
\ead{tangxm@hlju.edu.cn}
\cortext[cor]{Corresponding author.}
\address[hrb]{School of Mathematical Sciences, Harbin Normal University, Harbin, China}
\address[hlj]{School of Mathematics and Statistics, Heilongjiang University, Harbin, China}
\begin{abstract}
Let $\mathcal D(n)$ be the contact Lie superalgebra with even part
$W(1;n)$ over an algebraically closed field of characteristic $p>3$.
Yao and Zhou classified the simple $\mathcal D(n)$-modules
with $p$-characters of height at most one. A height-preserving change of coordinates
relates their parameters to the generalized $p$-characters used here.
For $p$-characters of height at least two, we give a uniform description
of the simple modules and the structure of the Kac modules.
For each simple module $S$ of the nonnegative subalgebra, we construct
a polynomial of degree $p^n/a_S$, where
$a_S$ is a power of $p$ determined by $S$. Its monic divisors
parametrize the graded submodules of the induced Kac module.
The distinct roots label the simple quotients, each of dimension
$2a_S\dim S$, and the root multiplicities give their composition
multiplicities.
For characters supported in a single positive degree below maximal
height, we prove that the Kac modules are uniserial and compute their
lengths. When the support index is divisible by $p$, its base-$p$
digits determine the only weight at which the length can exceed one.
At maximal height we describe the blocks and projective covers for
two central reductions. Over the polynomial subalgebra generated by
the central powers, the even and ordinary centers of the enveloping
algebra have ranks $p^n$ and $2p^n$, respectively.
\end{abstract}
\end{frontmatter}
\thispagestyle{plain}
\setlength{\abovedisplayskip}{9pt plus 2pt minus 4pt}
\setlength{\belowdisplayskip}{9pt plus 2pt minus 4pt}

\setcounter{tocdepth}{2}
\begingroup
\makeatletter
\renewcommand*\l@section[2]{%
  \addvspace{5pt}\begingroup\bfseries
  \@dottedtocline{1}{0pt}{1.65em}{#1}{#2}\endgroup\nobreak}
\renewcommand*\l@subsection{\@dottedtocline{2}{1.65em}{2.6em}}
\noindent{\large\bfseries\contentsname}\par\nobreak\vspace{4pt}
\@starttoc{toc}
\makeatother
\endgroup
\par\vspace{1em}

\section{Introduction}

In characteristic $p>3$, Kaplansky's construction for the additive
group of $\F_{p^n}$ \cite[\S~III(a)]{Kap} yields the finite-dimensional
simple contact Lie superalgebra $\mathcal D(n)$
(Proposition~\ref{prop:contact} and \eqref{eq:isoYZ}).
The classification of finite-dimensional simple Lie superalgebras
in prime characteristic remains open in general \cite{BGL,TL}.
For a given family such as $\mathcal D(n)$, a natural representation
problem is to classify its simple modules for each $p$-character.

Over an algebraically closed field, fix a generalized $p$-character $\chi$ of height $r$.
For the nonnegative subalgebra $\bfr$, a simple graded $\bfr$-module $S$ of
$p$-character $\chi|_{\bfr_{\ev}}$ induces the Kac module $\I(S)$.
Yao and Zhou \cite{YZ} treated $r\le1$, where $\dim S=1$.
In Zhou's classification via Whittaker vectors for $r=2,3$ \cite[Theorems~4.1 and~5.1]{Zhou26},
$\I(S)$ is simple with
\[
 \dim S=2p,\qquad \dim\I(S)=2p^n\dim S=4p^{n+1}.
\]
In general, $\dim S$ can grow with $n$ and $\I(S)$ can have nonisomorphic simple quotients.

The even part $\mathcal D(n)_{\ev}=W(1;n)$ is a Zassenhaus algebra. Feldvoss and Nakano \cite{FN} studied $W(1;1)$. For $W(m;\mathbf1)$ in $m$ variables of height one, Holmes
\cite{Holmes} classified simple modules of character height $\le1$.
Shu's theory of generalized restricted representations
\cite{Shu97,Shu98} applies to all $W(1;n)$.
For truncated current algebras of $W(1;1)$, Chang, Hou and Hu
\cite{CHH} classified simple modules at heights $\le1$ and studied
a family at higher heights. For reductive Lie algebras with
characters of standard Levi form, Li, Shu and Yao \cite{LSY} obtained
Loewy length formulas for baby Verma modules under the Vogan conjecture.

In one even and one odd variable the algebra of all special vector
fields is the Zassenhaus Lie superalgebra $\mathcal Z(n)$.
Yao, Shu and Li \cite{YSL} studied its generalized restricted
modules. Yao and Chaolu \cite{YC} treated height zero, and
Yao \cite{Yao} classified the simple modules at height one.
Yao and Zhou \cite[Proposition~2.6]{YZ} proved that
$\mathcal D(n)\subsetneq\mathcal Z(n)$.
For the Hamiltonian series,
Zhang and Chen \cite{ZC} proved simplicity of the generalized
reduced Kac modules of $H(2,1;\mathbf t)$ at height zero and
classified the simple modules at that height. Here $\mathbf t$
records the divided power heights of the even variables.

For restricted Lie superalgebras, Wang and Zhao \cite{WZ} related
divisibility of simple dimensions to the stabilizer of a character.
Shu \cite{Shu24,Shu26} and, for the strange classical series, Ren,
Shu, Yang and Zhang \cite{RSYZ} studied maximal dimensions.
For the Witt superalgebra $W(n)$, Shu and Zhang \cite{SZ} studied
restricted simple and projective modules, and Duan and Xie
\cite{DX} computed Cartan invariants at heights at most one.
For the special Lie superalgebra $S(n)$, Duan \cite{Duan} determined the composition factors of
Kac modules at height one and studied projectives and blocks.
Liu, Wang and Yuan \cite{LWY} determined composition factors of
restricted Kac modules for contact Lie superalgebras of odd type.
For the special contact series of odd type, Wang, Yuan and Liu
\cite{WYL} determined the socles of restricted Kac modules and
characterized their simplicity.

Inspired by \cite{YZ}, in this paper we classify the simple
$\mathcal D(n)$-modules for generalized $p$-characters $\chi$ of
height $2\le r\le p^n-1$. For $I=\I(S)$ we construct an endomorphism
$\Theta$ with minimal polynomial $P_S(T)$. Its monic divisors $f,g$
parametrize the graded submodules of $I$ in reverse divisibility order.
Its distinct roots $\alpha$ index the simple quotients.
\[
 \begin{aligned}
 f&\longmapsto f(\Theta)I,&
 f(\Theta)I\subseteq g(\Theta)I&\ \Longleftrightarrow\ g\mid f,\\
 \alpha&\longmapsto L(S,\alpha)=I/(\Theta-\alpha)I,&
 [I:L(S,\alpha)]&=\operatorname{ord}_{\alpha}P_S.
 \end{aligned}
\]
Here $f(\Theta)I$ is the image of $f(\Theta)$. The number $[I:L(S,\alpha)]$ counts
the composition factors of $I$ isomorphic to $L(S,\alpha)$, and
$\operatorname{ord}_{\alpha}P_S$ is the multiplicity of $\alpha$ as a root of $P_S$.

If $P_S(T)=(T-\alpha)^e$, the submodules $(\Theta-\alpha)^jI$
for $0\le j\le e$ form a chain with all $e$ successive quotients
isomorphic to $L(S,\alpha)$. Thus $I$ has a unique simple quotient
and is itself simple exactly when $e=1$. We prove that $P_S$ has this
form and compute $e$ when $r<p^n-1$ and $\chi$ is nonzero in exactly
one positive degree. At maximal height, we determine the blocks and the lengths of
the projective covers for both central reductions.

The paper is organized as follows.
In Section~\ref{sec:pre}, we identify the contact realizations of
$\mathcal D(n)$.
In Section~\ref{sec:reductions}, we define Kac modules, derive the change of
coordinates for $p$-characters and study parity reversal for $r\le1$.
In Section~\ref{sec:high}, we construct the polynomials from
endomorphisms of Kac modules and determine the image of the
reduced enveloping algebra with parity operator on their direct sum.
In Section~\ref{sec:data}, we construct the inducing modules and
derive length formulas for selected families of characters.
In Section~\ref{sec:top}, we study blocks and projective covers at
maximal height, complete the \hyperref[th:main]{classification}
and discuss descent to general fields.

\section{Contact realizations of \texorpdfstring{$\mathcal D(n)$}{D(n)}}\label{sec:pre}

We work over an algebraically closed field $\KK$ of characteristic
$p>3$. Put $q=p^n$ for $n\ge1$ and let $\F_q\subset\KK$ be the field
with $q$ elements. Modules over superalgebras are $\mathbb Z/2\mathbb Z$-graded,
submodules are graded and morphisms preserve parity unless
otherwise specified. In particular, all isomorphisms of
superalgebras and of supermodules preserve parity.
For ordinary algebras we use ungraded modules. For a graded space
$V=V_{\ev}\oplus V_{\od}$ the subscripts $\ev,\od$ indicate the even
and odd parts. We write $|v|$ for the parity of a homogeneous vector
$v$ and $\sdp V=\sdpair{\dim V_{\ev}}{\dim V_{\od}}$ for the
superdimension.
We write $\ideal{X}$ for the two-sided ideal generated by $X$ and
$\{a,\ldots,b\}=\{j\in\mathbb Z\mid a\le j\le b\}$ for integers $a,b$.

A nonzero module $M$ is \emph{simple} if its only graded submodules
are $0$ and $M$. When counting \emph{up to parity}, we identify $M$ with
its parity reversal $\Pi M$, where $(\Pi M)_{\bar i}=M_{\bar i+\od}$
with unchanged action. A simple module is of type~$\mathrm Q$
or \emph{self-associate} if $M\cong\Pi M$, and of type~$\mathrm M$
otherwise. The map $\Pi v\mapsto(-1)^{|v|}\Pi v$ identifies our
convention with the signed action $x\cdot\Pi v=(-1)^{|x|}\Pi(xv)$.

In the notation of the first author and Liu \cite[\S~2]{TL}, the contact
superalgebra $K(m,s;\mathbf t)$ has $m$ even and $s$ odd variables.
For one variable of each parity we have
\[
 K(1,1;(n))\cong\mathcal D(n)\subsetneq\mathcal Z(n),\qquad
 \sdp\mathcal D(n)=\sdpair{q}{q},\qquad
 \sdp\mathcal Z(n)=\sdpair{2q}{2q}.
\]
The presentations of Yao and Zhou \cite{YZ} and of the first author
and Liu \cite{TL} are related by two isomorphisms through the
divided power model $\g$.
\[
 \mathcal D(n)\xrightarrow[\;\eqref{eq:isoYZ}\;]{\ \iota\ }
 \g\xrightarrow[\;\eqref{eq:isoTL}\;]{\ \Phi\ } K(1,1;(n)).
\]
Sections~\ref{sec:vfields} and~\ref{sec:K} give the model and the
normalization of $\Phi$. In Section~\ref{sec:Dbasis} we determine
$\iota$ and its action on the filtration.

\subsection{Contact fields and Kaplansky's basis}\label{sec:vfields}
The divided power algebra $\mathcal O=\mathcal O(1;n)$
\cite[Chapter~2]{Strade} has basis $x^{(0)}=1,\ldots,x^{(q-1)}$, with
\[
 x^{(i)}x^{(j)}=\binom{i+j}{i}x^{(i+j)},\qquad
 \partial x^{(i)}=x^{(i-1)}.
\]
Set $x^{(k)}=0$ for $k\notin\{0,\ldots,q-1\}$ and write $f'=\partial f$.
Consider the superspace
$\g=\g_{\ev}\oplus\g_{\od}$ with $\g_{\ev}=\mathcal O\partial=W(1;n)$
and $\g_{\od}=\Pi\mathcal O$. For $a,b,f,g\in\mathcal O$, set
\begin{equation}\label{eq:g}
\begin{aligned}
 {}[a\partial,b\partial]&=(ab'-ba')\partial,\\
 {}[a\partial,\Pi f]&=\Pi(af'-\tfrac12a'f),&
 [\Pi f,\Pi g]&=fg\,\partial .
\end{aligned}
\end{equation}
Thus the odd part is the module of densities of weight $-1/2$
over $W(1;n)$. We verify the Lie superalgebra identities by realizing these brackets
as supercommutators of vector fields.

Let $\Lambda(\theta)=\KK\oplus\KK\theta$ be the exterior algebra
on one odd generator, so $\theta^2=0$. Put
$R_\theta=\mathcal O\otimes_\KK\Lambda(\theta)=\mathcal O\oplus\mathcal O\theta$.
Extend $\partial$ by $\partial\theta=0$ and define the odd derivation
$\partial_\theta$ by $\partial_\theta\mathcal O=0$ and $\partial_\theta\theta=1$.
The special vector fields form $R_\theta\partial\oplus R_\theta\partial_\theta$. Consider the rank $\sdpair{0}{1}$
distribution generated by $\nabla=\partial_\theta-\tfrac12\theta\partial$.
Its square is $-\partial/2$, so the distribution and its bracket generate all special fields over $R_\theta$. The contact algebra is the normalizer
of $R_\theta\nabla$ among the special fields.

\begin{proposition}\label{prop:contact}
The contact algebra normalizing $R_\theta\nabla$ is isomorphic to the
Lie superalgebra $\g$ of \eqref{eq:g} via
\[
 a\partial\longmapsto X_a=a\partial+\tfrac12a'\theta\partial_\theta,
 \qquad \Pi f\longmapsto V_f=f(\partial_\theta+\tfrac12\theta\partial).
\]
Moreover, $\g$ is isomorphic to Kaplansky's algebra on
$(\F_q,+)$ with odd bracket coefficient $-1$.
\end{proposition}
\begin{proof}
For even $X_{\ev}=a\partial+b\theta\partial_\theta$ and odd
$X_{\od}=c\theta\partial+f\partial_\theta$ we obtain
\[
 [X_{\ev},\nabla]=\tfrac12(a'-b)\theta\partial-b\partial_\theta,\qquad
 [X_{\od},\nabla]=(c-\tfrac12 f)\partial-\tfrac12\theta f'\partial_\theta .
\]
Since $[X,r\nabla]=X(r)\nabla+(-1)^{|X||r|}r[X,\nabla]$ for
homogeneous $X,r$, it suffices to test $\nabla$. Comparing the
coefficients of $\partial$ and $\partial_\theta$ gives
$b=a'/2$ and $c=f/2$, respectively. Direct computation gives
\[
 [X_a,X_b]=X_{ab'-ba'},\quad
 [X_a,V_f]=V_{af'-a'f/2},\quad [V_f,V_g]=X_{fg}.
\]
For the second assertion set $a=1+x^{(q-1)}$, $H_*=a\partial$,
$\mathsf{z}_\alpha=\sum_{i=0}^{q-1}\alpha^i x^{(i)}$ for $\alpha\in\F_q$.
The binomial theorem and $\alpha^q=\alpha$ yield
\[
 \mathsf{z}_\alpha \mathsf{z}_\beta=\mathsf{z}_{\alpha+\beta},\quad H_*(\mathsf{z}_\alpha)=\alpha \mathsf{z}_\alpha,
 \quad a^p=1 .
\]
In the middle identity the missing top term in $\partial \mathsf{z}_\alpha$
is restored by $x^{(q-1)}\partial \mathsf{z}_\alpha=\alpha x^{(q-1)}$.
Put $b=a^{(p+1)/2}$, so $b^2=a$ and $2ab'=a'b$.
The vectors $\mathsf{L}_\alpha=-\mathsf{z}_\alpha H_*$, $\mathsf{G}_\beta=\Pi(b\mathsf{z}_\beta)$
are bases by the Vandermonde determinant. Equation~\eqref{eq:g} gives
\[
 [\mathsf{L}_\alpha,\mathsf{L}_\beta]=(\alpha-\beta)\mathsf{L}_{\alpha+\beta},\quad
 [\mathsf{L}_\alpha,\mathsf{G}_\beta]=(\tfrac12\alpha-\beta)\mathsf{G}_{\alpha+\beta},\quad
 [\mathsf{G}_\alpha,\mathsf{G}_\beta]=-\mathsf{L}_{\alpha+\beta}.
\]
These are the constants of \cite[\S III(a)]{Kap}.
\end{proof}

\subsection{Simplicity and the contact bracket}\label{sec:K}
We use the homogeneous basis
\[
 \begin{array}{lll}
 E_i=x^{(i+1)}\partial,&-1\le i\le q-2,&\deg E_i=2i,\\
 Y_j=\Pi x^{(j)},&0\le j\le q-1,&\deg Y_j=2j-1 .
 \end{array}
\]
Write $\g_{[j]}$ for the degree-$j$ component and $\Span X$
for the $\KK$-linear span of $X$. With $d=E_{-1}$, $h=E_0$
and $u=Y_0$ we have
\[
 \begin{aligned}
 \g_{<0}&=\g_{[-2]}\oplus\g_{[-1]}=\KK d\oplus\KK u,\\
 \bfr&=\bigoplus_{j\ge0}\g_{[j]}
      =\Span\{E_i\mid i\ge0\}\oplus\Span\{Y_j\mid j\ge1\}.
 \end{aligned}
\]

Write $(\ad x)y=[x,y]$. We first prove simplicity from \eqref{eq:g}.
The odd part is irreducible over
$W(1;n)$. Indeed, if
$0\ne\sum_{j=0}^l c_jY_j\in M\subseteq\g_{\od}$ with $c_l\ne0$
and $M$ a $W(1;n)$-submodule, then
\begin{align*}
 (\ad d)^l\Big(\sum_{j=0}^l c_jY_j\Big)&=c_lu\in M,\\
 [E_i,u]&=-\tfrac12Y_i\in M\quad(0\le i\le q-2),\\
 [E_{q-2},Y_1]&=\tfrac32Y_{q-1}\in M.
\end{align*}
Thus $M=\g_{\od}$. For any nonzero ideal $\mathfrak k'$ of $W(1;n)$ the
same descent gives $d\in \mathfrak k'$. Hence
\begin{align*}
 \Span\{E_{-1},\ldots,E_{q-3}\}&=[d,W(1;n)]\subseteq \mathfrak k',\\
 2E_{q-2}&=[E_1,E_{q-3}]\in \mathfrak k'.
\end{align*}
It follows that $\mathfrak k'=W(1;n)$. Now let $\mathfrak k$ be a nonzero graded ideal
of $\g$. If $\mathfrak k_{\od}\ne0$, then $0\ne[\mathfrak k_{\od},u]\subseteq \mathfrak k_{\ev}$
by \eqref{eq:g}. In either case $\mathfrak k_{\ev}\ne0$, so
\[
 \mathfrak k_{\ev}=W(1;n),\qquad
 \g_{\od}=[W(1;n),\g_{\od}]=[\mathfrak k_{\ev},\g_{\od}]\subseteq \mathfrak k_{\od}.
\]
Thus $\mathfrak k=\g$, recovering \cite[Proposition~2.2]{YZ}.

To construct $\Phi$, we use the contact bracket of \cite[\S~2]{TL}.
Put $R_\zeta=\mathcal O\otimes_\KK\Lambda(\zeta)$ with
$\zeta$ odd. The contact bracket on $R_\zeta$ is defined by
\[
 [F,G]_K=D_K(F)(G)-2(\partial F)G,\qquad F,G\in R_\zeta ,
\]
where the contact operator $D_K(F)$ is determined by linearity and
\[
 D_K(a)=2a\partial+\zeta a'\partial_\zeta,\qquad
 D_K(f\zeta)=f\zeta\partial-f\partial_\zeta\qquad(a,f\in \mathcal O).
\]
By definition $K(1,1;(n))=[R_\zeta,R_\zeta]_K$. Direct substitution gives
\[
 [a,b]_K=2(ab'-a'b),\qquad
 [a,f\zeta]_K=(2af'-a'f)\zeta,\qquad
 [f\zeta,g\zeta]_K=-fg.
\]

The first bracket fixes the normalization $a\partial\mapsto a/2$.
The third then requires $-\omega^2=1/2$ for the image
$\Pi f\mapsto\omega f\zeta$. Choose such an $\omega\in\KK$ and set
\begin{equation}\label{eq:isoTL}
 \Phi\colon\g\longrightarrow R_\zeta,\qquad
 a\partial\longmapsto \tfrac12 a,\qquad
 \Pi f\longmapsto \omega f\zeta .
\end{equation}
\begingroup
\setlength{\jot}{5pt}
\setlength{\abovedisplayskip}{12pt plus 2pt minus 3pt}
\setlength{\belowdisplayskip}{12pt plus 2pt minus 3pt}
\setlength{\abovedisplayshortskip}{5pt plus 2pt}
\setlength{\belowdisplayshortskip}{10pt plus 2pt minus 2pt}
This is a linear bijection. Comparing with \eqref{eq:g} gives
\begin{align*}
 [a/2,b/2]_K&=\tfrac12(ab'-ba')=\Phi([a\partial,b\partial]),\\
 [a/2,\omega f\zeta]_K&=\omega(af'-\tfrac12 a'f)\zeta
                          =\Phi([a\partial,\Pi f]),\\
 [\omega f\zeta,\omega g\zeta]_K&=-\omega^2fg
                          =\tfrac12 fg=\Phi([\Pi f,\Pi g]).
\end{align*}
Since $\g$ is nonabelian and simple, $[\g,\g]=\g$. Consequently
\[
 K(1,1;(n))=[R_\zeta,R_\zeta]_K
           =\Phi([\g,\g])=\Phi(\g)=R_\zeta .
\]
This identification recovers the vector fields in Proposition~\ref{prop:contact}.
Indeed, substituting $\zeta=-\omega\theta$ and
$\partial_\zeta=-\omega^{-1}\partial_\theta$ gives
\[
 \begin{aligned}
 D_K(\Phi(a\partial))&=X_a,\\
 D_K(\Phi(\Pi f))&=-\omega^2 f\theta\partial+f\partial_\theta=V_f .
 \end{aligned}
\]

\subsection{Grading and structure constants}
For later computations the relations in our basis are
\begin{equation}\label{eq:structure}
\begin{aligned}
 {}[E_i,E_j]&=\left(\binom{i+j+1}{i+1}-\binom{i+j+1}{j+1}\right)E_{i+j},\\
 {}[E_i,Y_j]&=\left(\binom{i+j}{i+1}-\tfrac12\binom{i+j}{i}\right)Y_{i+j},\\
 {}[Y_i,Y_j]&=\binom{i+j}{i}E_{i+j-1}.
\end{aligned}
\end{equation}
A term whose output index is out of range is zero before its
coefficient is evaluated. For $m\ge0$ we put $\binom mk=0$ if
$k<0$ or $k>m$. We have $\bfr=\KK h\oplus\nfr$, where
$\nfr=\bigoplus_{j>0}\g_{[j]}$ is the positive part. In particular,
\begin{equation}\label{eq:negative}
 [d,E_i]=E_{i-1},\quad [d,Y_j]=Y_{j-1},\quad
 [E_i,u]=-\tfrac12Y_i,\quad [Y_j,u]=E_{j-1},\quad u^2=d/2 .
\end{equation}
In the third identity $i\ge0$.

\begin{remark}\label{rem:truncation}
The super Jacobi identity forces the truncation length in
\eqref{eq:structure} to be a power of $p$. To see this, take an arbitrary
integer $q\ge2$ with even basis $E_{-1},\ldots,E_{q-2}$ and
odd basis $Y_0,\ldots,Y_{q-1}$, retaining the convention that
out-of-range terms vanish. For $1\le i<q$ we have
$[Y_i,Y_{q-i}]=0$ since $E_{q-1}=0$. As $d=E_{-1}$ is even,
\begin{align*}
 0=[d,[Y_i,Y_{q-i}]]
   &=[Y_{i-1},Y_{q-i}]+[Y_i,Y_{q-i-1}]\\
   &=\left(\binom{q-1}{i-1}+\binom{q-1}{i}\right)E_{q-2}
     =\binom qi E_{q-2}.
\end{align*}
Since $E_{q-2}\ne0$, all intermediate binomial coefficients vanish
in $\KK$. Write $q=p^e m$ with $p\nmid m$. If $m>1$, then the coefficient
of $X^{p^e}$ in
\[
 (1+X)^q=(1+X^{p^e})^m
\]
is $m\ne0$ in $\KK$, a contradiction. Hence $q=p^e$.
\end{remark}

\endgroup
\subsection{The Yao--Zhou basis and filtration}\label{sec:Dbasis}
In the presentation of Yao and Zhou \cite[Definition~2.1, pp.~105--106]{YZ},
$\mathcal D(n)$ has even basis $\{y_i\}_{i=-1}^{q-2}$ and odd basis
$\{z_i\}_{i=-1}^{q-2}$. For $-1\le i,j\le q-2$ the defining relations are
\[
\begin{aligned}
 {}[y_i,y_j]&=\left(\binom{i+j}{j-1}-\binom{i+j}{i-1}\right)y_{i+j}
                 &&(i+j\ge0),\\
 {}[y_i,z_j]&=\left(\binom{i+j+1}{j}-\tfrac12\binom{i+j+1}{i}\right)z_{i+j},\\
 {}[z_i,z_j]&=\binom{i+j+2}{i+1}y_{i+j+1}.
\end{aligned}
\]
Set $y_k=z_k=0$ for $k\notin\{-1,\ldots,q-2\}$.
As in \eqref{eq:structure}, a term outside this range vanishes
before its coefficient is evaluated. In particular,
$[y_{-1},z_{-1}]=0$.
For $i+j=-1$ the even bracket follows from the other two relations.
Indeed, $[y_0,z_{-1}]=-\tfrac12z_{-1}$, so the super Jacobi identity gives
\[
 [y_0,y_{-1}]=[y_0,[z_{-1},z_{-1}]]
   =2[[y_0,z_{-1}],z_{-1}]=-y_{-1}.
\]
Thus $[y_{-1},y_0]=y_{-1}$ without using a binomial coefficient
with negative upper index.

The relation $[z_{-1},z_j]=y_j$ corresponds to $[u,Y_{j+1}]=E_j$
in \eqref{eq:negative}. Accordingly, the isomorphism with \eqref{eq:g} is
\begin{equation}\label{eq:isoYZ}
 \iota\colon\mathcal D(n)\xrightarrow{\cong}\g,\qquad
 y_i\longmapsto E_i,\qquad z_i\longmapsto Y_{i+1}
 \quad(-1\le i\le q-2).
\end{equation}
The map $\iota$ sends each homogeneous basis bijectively to the
corresponding basis of $\g$. For $i+j\ge0$, Pascal's identity gives
\[
 \binom{i+j+1}{i+1}-\binom{i+j+1}{j+1}
 =\binom{i+j}{j-1}-\binom{i+j}{i-1},
\]
so $[E_i,E_j]=\iota([y_i,y_j])$. The boundary cases follow from
$[E_{-1},E_0]=E_{-1}$ and $[E_{-1},E_{-1}]=0$. For the mixed bracket with $i+j\ge-1$ use
$\binom{i+j+1}{i+1}=\binom{i+j+1}j$. Equation~\eqref{eq:structure} gives
\begin{align*}
 [E_i,Y_{j+1}]
   &=\left(\binom{i+j+1}{j}-\tfrac12\binom{i+j+1}{i}\right)Y_{i+j+1}
     =\iota([y_i,z_j]),\\
 [Y_{i+1},Y_{j+1}]
   &=\binom{i+j+2}{i+1}E_{i+j+1}=\iota([z_i,z_j]).
\end{align*}
In the omitted mixed case $[E_{-1},Y_0]=0=\iota([y_{-1},z_{-1}])$.
At the upper boundary the output indices are out of range on both sides
simultaneously.
In particular, $\iota$ requires no choice of a square root.
The factor $1/\sqrt2$ in the vector fields of
\cite[Proposition~2.6]{YZ} is absorbed by setting $\vartheta=\theta/\sqrt2$,
since
\[
 \frac{x^{(i+1)}}{\sqrt2}(\vartheta\partial+\partial_\vartheta)
 =x^{(i+1)}(\tfrac12\theta\partial+\partial_\theta)=V_{x^{(i+1)}} .
\]

Combining \eqref{eq:isoYZ} and \eqref{eq:isoTL}, we obtain the
isomorphism $\Phi\circ\iota$ on the original basis.
\[
 \renewcommand{\arraystretch}{1.28}
 \begin{array}{ccccc}
 \mathcal D(n)&\xrightarrow{\ \iota\ }&\g&
      \xrightarrow{\ \Phi\ }&K(1,1;(n))\\[2pt]
 y_i&\longmapsto&E_i&\longmapsto&\tfrac12 x^{(i+1)}\\
 z_i&\longmapsto&Y_{i+1}&\longmapsto&\omega x^{(i+1)}\zeta .
 \end{array}
\]

Write $\mathcal F_i$ for the subspace denoted by $\g_i$ in
\cite[\S 2.4]{YZ}. The descending filtration of $\mathcal D(n)$
used there is
\begin{equation}\label{eq:filterYZ}
 \mathcal F_i=\Span\{y_j,z_j\mid j\ge i\},\qquad
 \iota(\mathcal F_i)=\bigoplus_{k\ge 2i}\g_{[k]}
 \qquad(i\in\mathbb Z).
\end{equation}
Indeed, $\deg\iota(y_j)=2j$ and $\deg\iota(z_j)=2j+1$. Hence
\[
 0=\mathcal F_{q-1}\subsetneq\mathcal F_{q-2}
 \subsetneq\cdots\subsetneq\mathcal F_0\subsetneq\mathcal F_{-1}=\mathcal D(n),
 \qquad [\mathcal F_i,\mathcal F_j]\subseteq\mathcal F_{i+j}.
\]
In particular, $\iota(\mathcal F_0)=\bfr=\KK h\oplus\nfr$ and
$\g_{[0]}=\KK h$.

\section{Central reductions and modules of low height}\label{sec:reductions}

A generalized $p$-character is a linear form $\chi\in\g_{\ev}^*$.
Its \emph{height} $r=r(\chi)$ is defined by
\[
 r(0)=-1,\qquad r(\chi)=1+\max\{i\mid \chi(E_i)\ne0\}\quad(\chi\ne0).
\]
Extend the linear form $\eta$ on the even part
of $\mathcal D(n)$ by zero on the odd part.
The \emph{height} of the $p$-character $\eta$ with respect to the
filtration \eqref{eq:filterYZ} is denoted by $\operatorname{ht}(\eta)$ and is given by
\[
 \operatorname{ht}(\eta)=\min\{i\ge-1\mid \eta(\mathcal F_i)=0\}
 =\begin{cases}
 -1 & \eta=0,\\
 1+\max\{j\mid \eta(y_j)\ne0\}&\eta\ne0 .
 \end{cases}
\]

\subsection{Central powers and the PBW basis}\label{sec:powers}
For the nonnegative part of $W(1;n)$ we need the scalar in the
derivation power. We include the computation since the sign at
$i=p^a-1$ enters the change of character below. With
$E_i=x^{(i+1)}\partial$ we obtain
\begin{equation}\label{eq:power}
 E_i^{[p]}=
 \begin{cases}
 h&i=0,\\
 -E_{pi}&i=p^a-1,\quad 1\le a<n,\\
 0&\text{otherwise}
 \end{cases}
 \qquad(0\le i\le q-2).
\end{equation}
Here $[p]$ denotes $p$-fold composition on $\mathcal O$. We verify the
sign directly in our divided power basis. For background on
the minimal $p$-envelope see \cite{Chen}.

Indeed, $h$ acts on $x^{(b)}$ by $b$. For $i>0$ put $m=i+1$ and
$f=x^{(m)}$. Expanding $(f\partial)^p$ by the product rule gives
$\sum_{j=1}^p f_j\partial^j$, with $f_p=f^p=0$ by the divided
power multiplication. The difference $(f\partial)^p-f_1\partial$
is a derivation killing $x^{(1)}$. It therefore kills
$x^{(b)}=(x^{(1)})^b/b!$ for $b<p$. Applying it successively for
$b=2,\ldots,p-1$ gives $f_b=0$. Thus $f_1=E_i^p(x^{(1)})$ determines
the power. It is zero if $pi+1\ge q$. Otherwise
\[
 f_1=C_i x^{(pi+1)},\qquad
 C_i=\prod_{j=1}^{p}\binom{1+ji}{m}
     =\frac{(pi+1)!}{(m!)^p}\prod_{j=1}^{p-1}(1+ji),
\]
where the integer product is evaluated before reduction. Write
$s_p(m)$ for the base-$p$ digit sum and $a=v_p(m)$.
Since $s_p(pi+1)=s_p(m)+(p-1)a$, Legendre's formula gives
\[
 v_p(C_i)=s_p(m)-1-a+\sum_{j=1}^{p-1}v_p(1+ji)
          \ \ge\ s_p(m)-1 .
\]
The term with $j=1$ supplies $a$. Hence $C_i=0$ in $\KK$ unless
$m=p^a$. In that case the first binomial is $1$ and for
$2\le j\le p$ the digit in position $a$ of
$1+ji=(j-1)p^a+(p^a-j+1)$ is $j-1$. Lucas' formula yields
$C_i=(p-1)!=-1$ in $\KK$, proving \eqref{eq:power}.

For $n>1$, $d^p$ is not special since it takes $x^{(1)}$ to $0$ and
$x^{(p)}$ to $1$. We have $d^q=0$ as a derivation of $\mathcal O$.

In the universal enveloping algebra $U(\g)$ the even elements
\[
 Z_{-1}=d^q,\qquad Z_i=E_i^p-E_i^{[p]}\quad(0\le i\le q-2)
\]
are central. Indeed their adjoint actions vanish on the even part by
\eqref{eq:power}. Each such action is an even derivation of $\g$.
An even derivation $\Delta$ vanishing on $\g_{\ev}$ satisfies
$0=\Delta[u,u]=2[\Delta u,u]$, hence $\Delta u=0$.
Now $0=\Delta[u,\Pi f]=[u,\Delta(\Pi f)]$ proves the assertion.
For a superalgebra $U$, write $\mathrm Z_{\mathrm{ord}}(U)$ for the center of the underlying
associative algebra of $U$ and $\mathrm Z_{\ev}(U)$ for its even
part. We use the central subalgebra
\[
 Z=\KK[Z_{-1},Z_0,\ldots,Z_{q-2}]\subseteq\mathrm Z_{\ev}(U(\g)).
\]
The basis argument below shows that $Z$ is a polynomial algebra. The inclusion is
strict by Corollary~\ref{cor:centers}. Specializing its generators
gives our central reduction
\begin{equation}\label{eq:red}
 \U(\g)=U(\g)\big/\big\langle Z_{-1}-\chi(d)^q,\,
              Z_i-\chi(E_i)^p\ (0\le i\le q-2)\big\rangle .
\end{equation}
Define $\U(\bfr)$ using the relations with $i\ge0$. The zero
character gives the generalized restricted modules.

The Poincar\'e--Birkhoff--Witt (PBW) theorem, with $d,u$ first, gives
\begin{equation}\label{eq:free}
 \U(\g)=\bigoplus_{i=0}^{q-1}\bigoplus_{j=0}^1
 d^iu^j\U(\bfr),\qquad
 \dim\U(\g)=q p^{q-1}2^q.
\end{equation}
Indeed the leading terms of the central relations are pure powers
of distinct even variables. Multiplying reduced PBW monomials by
all monomials in the $Z_i$ gives a triangular basis of $U(\g)$.
Hence the $Z_i$ are algebraically independent, and the reduced PBW
monomials form a homogeneous $Z$-basis of $U(\g)$.

\subsection{Kac modules and simple quotients}\label{sec:existence}
For a simple $\U(\bfr)$-module $S$, the \emph{Kac module}
induced from $S$ is
\[
 \I(S)=\U(\g)\otimes_{\U(\bfr)}S,\qquad
 x(a\otimes s)=xa\otimes s\quad(x\in\g).
\]
We write $I=\I(S)$ and identify $S$ with $1\otimes S\subseteq I$.

Since $2u^2=[u,u]=d$, \eqref{eq:free} yields
\[
 I=\bigoplus_{i=0}^{2q-1}u^iS,\qquad
 u^{2j}=2^{-j}d^j,\qquad u^{2j+1}=2^{-j}d^ju .
\]
In particular $\sdp\I(S)=\sdpair{q\dim S}{q\dim S}$.

Every simple $\g$-module $M$ has a unique character in
\eqref{eq:red}. Indeed $M$ is generated by any nonzero homogeneous
vector and is finite over $Z$. Choose a maximal ideal $\mathfrak m_Z$
in its support. Nakayama's lemma gives $\mathfrak m_Z M\ne M$,
so graded simplicity implies $\mathfrak m_Z M=0$. The residue field is $\KK$ and the required
$p$th and $q$th roots are unique. Thus even without a dimension
hypothesis the module is finite-dimensional. Choosing a simple
$\bfr$-submodule $S\subset M$ gives a surjection
\begin{equation}\label{eq:surj}
 \I(S)\longrightarrow M,\qquad a\otimes s\longmapsto as .
\end{equation}

For a superalgebra $U$ the superscript $\#$ denotes the ordinary
algebra obtained by adjoining the parity operator $\epsilon$,
\[
 U^\#=U\oplus U\epsilon,\qquad \epsilon^2=1,\qquad
 \epsilon x=(-1)^{|x|}x\epsilon\quad(x\text{ homogeneous}).
\]
The $+1$ and $-1$ eigenspaces of $\epsilon$ are the even and odd
parts of a graded $U$-module. Thus ordinary $U^\#$-modules correspond
to graded $U$-modules with parity-preserving morphisms. We write
$\A=\U(\g)^\#$ and $\B=\U(\bfr)^\#$.

\subsection{A height-preserving change of coordinates}\label{sec:comparison}
Let $M$ be a simple $\mathcal D(n)$-module with $p$-character $\eta$
in the sense of Yao and Zhou \cite{YZ}. Via \eqref{eq:isoYZ}, the
scalars by which the central elements $Z_i$ act on $M$ determine
its generalized $p$-character $\chi$ in the framework of Shu
\cite{Shu97,Shu98}. We express $\chi$ in terms of $\eta$ and
identify the corresponding Kac modules.

For an even basis element $e$ with assigned exponent $p^s$ and
generalized power $e^{\varpi_s}$, the definition in
\cite[\S~2.2]{YZ} gives
\[
 (e^{p^s}-e^{\varpi_s})|_M=\eta(e)^{p^s}\id_M .
\]
In \cite[\S 2.4]{YZ} the exponents on $y_{-1},y_0,y_i$ $(i>0)$
are $q,p,q$, respectively, and the corresponding generalized powers
are $0,y_0,0$. With $\eta_i=\eta(y_i)$, \eqref{eq:isoYZ} gives
\begin{equation}\label{eq:wide}
 \widehat U_\eta(\g)=U(\g)\big/
 \big\langle d^q-\eta_{-1}^q,\ h^p-h-\eta_0^p,\
               E_i^q-\eta_i^q\ (1\le i\le q-2)\big\rangle .
\end{equation}
We use a hat for this choice of powers also on $\bfr$ and after
adjoining the parity operator. Put
\[
 \mathcal E_n=\{p^b-1\mid 1\le b<n\},\qquad Q=q/p .
\]

\begin{proposition}\label{prop:compare}
Write $\chi_i=\chi(E_i)$. The coordinate change
\begin{equation}\label{eq:conversion}
 \chi_i=
 \begin{cases}
 \eta_i+\eta_{pi}^{\,1/p}&i\in\mathcal E_n,\\
 \eta_i&i\notin\mathcal E_n
 \end{cases}
\end{equation}
for $-1\le i\le q-2$ is bijective and preserves height. For these parameters the identity
on generators gives a surjection
$\widehat U_\eta(\g)\twoheadrightarrow\U(\g)$ whose kernel is
generated by central nilpotent elements of $\widehat U_\eta(\bfr)$.
It induces a bijection on isomorphism classes of simple modules.
For every simple inducing module $S$ there is a natural isomorphism
\begin{equation}\label{eq:indYZ}
 \widehat U_\eta(\g)\otimes_{\widehat U_\eta(\bfr)}S
 \ \cong\ \U(\g)\otimes_{\U(\bfr)}S .
\end{equation}
These assertions are compatible with parity reversal.
\end{proposition}
\begin{proof}
If $i\in\mathcal E_n$, then $pi>i$ and $pi\notin\mathcal E_n$.
Thus the inverse of \eqref{eq:conversion} subtracts $\chi_{pi}^{1/p}$
at these indices. The largest nonzero index is unchanged, so
\eqref{eq:filterYZ} gives $\operatorname{ht}(\eta)=r(\chi)$.
For $i>0$ put $\mathsf{w}_i=Z_i-\chi_i^p$ in $U(\g)$.

For $i>0$ outside $\mathcal E_n$ we have $E_i^q-\eta_i^q=\mathsf{w}_i^Q$.
For $i\in\mathcal E_n$, necessarily $n\ge2$, and \eqref{eq:power} gives
\begin{align}
 E_i^q&=(\mathsf{w}_i+\chi_i^p-E_{pi})^Q
       =\mathsf{w}_i^Q+\chi_i^q-(\mathsf{w}_{pi}+\chi_{pi}^p)^{Q/p},\nonumber\\
 E_i^q-\eta_i^q&=\mathsf{w}_i^Q-\mathsf{w}_{pi}^{Q/p} .\label{eq:exceptionalpower}
\end{align}
In $\widehat U_\eta(\g)$, $\mathsf{w}_{pi}^Q=0$, hence $\mathsf{w}_i^q=0$ in the
exceptional case as well. The ideal generated by the $\mathsf{w}_i$ is
nilpotent, and its quotient imposes exactly \eqref{eq:red}.
The same argument applies to $\bfr$. A nilpotent graded ideal
annihilates every simple module. On the left of \eqref{eq:indYZ}
each generator of the kernel acts by
\[
 \mathsf{w}_i(a\otimes v)=a\otimes \mathsf{w}_i v=0 .
\]
Passing to the quotient thus gives \eqref{eq:indYZ}, with inverse
$\bar a\otimes v\mapsto a\otimes v$.
\end{proof}

Under the identification \eqref{eq:isoYZ}, equation
\eqref{eq:conversion} gives
\[
 \chi=\eta\quad\Longleftrightarrow\quad
 \eta_{pi}=0\quad\text{for all }i\in\mathcal E_n .
\]
Since $pi\ge p(p-1)$ for $i\in\mathcal E_n$, the two characters
coincide whenever $r\le p^2-p$. For $n\ge2$ the first difference occurs at
$r=p^2-p+1$, since then $\chi_{p-1}-\eta_{p-1}=\eta_{p^2-p}^{1/p}\ne0$.

For use at maximal height, let $R_\eta$ be the central subalgebra of
$\widehat U_\eta(\g)$ generated by the $\mathsf{w}_i$ for $i>0$.
\begin{lemma}\label{lem:base}
The ring $R_\eta$ is local with residue field $\KK$, maximal ideal
$\mathfrak m=\ideal{\mathsf{w}_i\mid i>0}$, and dimension $Q^{q-2}$. Moreover
$\widehat U_\eta(\g)$ is free over $R_\eta$, and reduction modulo
$\mathfrak m$ gives $\U(\g)$. The same assertions on freeness and
reduction hold after adjoining the parity operator.
\end{lemma}
\begin{proof}
The PBW freeness over $Z$ proved above identifies $R_\eta$ with the
polynomial algebra in the $\mathsf{w}_i$ modulo the relations
\[
 \mathsf{w}_j^Q=0\quad(j\notin\mathcal E_n),\qquad
 \mathsf{w}_i^Q-\mathsf{w}_{pi}^{Q/p}=0\quad(i\in\mathcal E_n).
\]
Indeed \eqref{eq:wide} imposes only relations in $Z$, with
$Z_{-1},Z_0$ specialized to scalars. The pairs $(i,pi)$ are disjoint.
For such a pair the substitution $\mathsf{v}_i=\mathsf{w}_{pi}-\mathsf{w}_i^p$ changes its
relations to $\mathsf{v}_i^{Q/p}=\mathsf{w}_i^q=0$, since
$\mathsf{w}_{pi}^Q=\mathsf{v}_i^Q+\mathsf{w}_i^q$. Each pair contributes
$q(Q/p)=Q^2$ to the dimension and every remaining index
contributes $Q$. All variables are nilpotent. Base change of
the PBW basis over $Z$ proves the freeness assertions.
\end{proof}

By Lemma~\ref{lem:base}, $\dim\widehat U_\eta(\g)=Q^{q-2}\dim\U(\g)$.
If $n=1$, then $R_\eta=\KK$. For $n=2$ we have
$\mathcal E_2=\{p-1\}$, so
\begin{equation}\label{eq:character2}
 \chi_{p-1}=\eta_{p-1}+\eta_{p^2-p}^{1/p},
 \qquad \dim R_\eta=p^{p^2-2}.
\end{equation}
The factor $\dim R_\eta$ enters the formula for the lengths of
projective covers in Theorem~\ref{th:wide}.

\subsection{Parity reversal at low heights}\label{sec:low}

Suppose $r\le1$. Then $\chi_i=\eta_i$ for every $i$ by \eqref{eq:conversion}. In the notation of \cite[Proposition~2.7 and Lemma~2.8]{YZ},
take an even generating vector $v_\lambda$ and put
\[
 \Omega_\chi=\{s\in\KK\mid s^p-s=\chi(h)^p\},\qquad
 Z_\chi(\lambda)=\I(\KK v_\lambda),\qquad
 \nfr v_\lambda=0,\quad hv_\lambda=\lambda v_\lambda .
\]
Here $\lambda\in\Omega_\chi$ and $v_\lambda$ is even. Under \eqref{eq:indYZ} the PBW basis
of $K_\eta(\lambda)$ in \cite[\S 2.6]{YZ} becomes
\[
 y_{-1}^{\,i}z_{-1}^{\,j}\otimes v_\lambda
 \longmapsto d^iu^jv_\lambda,\qquad 0\le i<q,\quad j=0,1 .
\]

\medskip
\noindent\emph{The classification up to parity.}
We recall the following results of Yao and Zhou
\cite[Theorems~3.5, 4.2 and 5.2]{YZ}. Write $L_0(\lambda)$ for
the head of $Z_0(\lambda)$. This maximal semisimple quotient is simple.
\begin{itemize}
\item For $\chi=0$ the modules $L_0(\lambda)$, $\lambda\in\F_p$,
give the complete list. The only reducible Kac modules occur
at $\lambda=0,-1/2$.
\item For $r=0$ all $Z_\chi(\lambda)$ are simple. Omitting
$\lambda=0$ gives the list without repetition.
\item For $r=1$ the $Z_\chi(\lambda)$, $\lambda\in\Omega_\chi$,
are simple and pairwise distinct, and exhaust the list.
\end{itemize}

\noindent\emph{Parity of the exceptional maps.}
Set $a_i(\lambda)=d^iv_\lambda$, $b_i(\lambda)=d^iuv_\lambda$,
where $a_q(\lambda)=\chi(d)^q a_0(\lambda)$. For $r\le0$,
\eqref{eq:negative} gives
\[
 \nfr uv_0=0,\qquad huv_0=-\tfrac12uv_0,\qquad u^2v_0=\tfrac12dv_0 .
\]
With both generators even, the assignment
$v_{-1/2}\mapsto uv_0$ exchanges parities. Shifting the source gives a
parity-preserving map, extending the formula in
\cite[proof of Theorem~4.2]{YZ} to $\chi=0$.
\begin{equation}\label{eq:PhiYZ}
 \varphi_\chi\colon\Pi Z_\chi(-1/2)\longrightarrow Z_\chi(0),\qquad
 \begin{aligned}
 \Pi a_i(-1/2)&\longmapsto b_i(0),\\
 \Pi b_i(-1/2)&\longmapsto\tfrac12a_{i+1}(0).
 \end{aligned}
\end{equation}
For $r=0$ the image of $\Pi b_{q-1}(-1/2)$ is
$\tfrac12\chi(d)^qv_0\ne0$, so
$Z_\chi(0)\cong\Pi Z_\chi(-1/2)$.
For $\chi=0$ we have
\[
 \ker\varphi_0=\KK\Pi b_{q-1}(-1/2),\qquad
 \operatorname{coker}\varphi_0=\KK\overline{v}_0 .
\]
Both lines are even. Hence the sequences of
\cite[Propositions~3.2, 3.3 and Corollary~3.6]{YZ} read
\begin{align}
 0&\longrightarrow\Pi L_0(-1/2)\longrightarrow Z_0(0)
      \longrightarrow\KK\longrightarrow0,\label{eq:seq0}\\
 0&\longrightarrow\Pi\KK\longrightarrow Z_0(-1/2)
      \longrightarrow L_0(-1/2)\longrightarrow0 .\label{eq:seq1}
\end{align}
Both sequences are nonsplit since each middle term restricts to
the regular module of the local algebra $\KK[u]/\ideal{u^{2q}}$. Thus
\[
 \sdp L_0(\lambda)=
 \begin{cases}
 \sdpair{1}{0}&\lambda=0,\\
 \sdpair{q}{q-1}&\lambda=-1/2,\\
 \sdpair{q}{q}&\text{otherwise}.
 \end{cases}
\]

\noindent\emph{Counting isomorphism classes.}
Neither exceptional head is isomorphic to its parity reversal,
by its superdimension. For a simple $Z_\chi(\lambda)$, such an
isomorphism would give a nonzero odd vector
$w=\sum_{i=0}^{q-1}c_i b_i(\lambda)$ with $\nfr w=0$ and $hw=\lambda w$.
Suppressing $\lambda$, we have
\[
 hb_i=(\lambda-i-\tfrac12)b_i,\qquad
 Y_jb_i=(-1)^{j-1}
 \left(\lambda\binom i{j-1}-\tfrac12\binom ij\right)a_{i-j+1}
 \quad(1\le j<q),
\]
by commuting $Y_j$ past $d^i$ in \eqref{eq:negative}, with $a_k=0$
for $k<0$. For any $c_i\ne0$ the weight equation gives
$i=-1/2$ in $\KK$, so $i<q-1$. With $[a_k]$ denoting coefficient
extraction, we obtain
\begin{align*}
 0=[a_0]Y_{i+1}w&=(-1)^i\lambda c_i
       \quad\Longrightarrow\quad\lambda=0,\\
 0=[a_i]Y_1w&=(\lambda-i/2)c_i=\tfrac14c_i\ne0,
\end{align*}
a contradiction. Thus each class up to parity gives two isomorphism
classes. In the last column $m$ counts classes up to parity of
the indicated total dimension.
\[
\begin{array}{cccc}
\toprule
 r&\text{up to parity}&\text{isomorphism classes}&(\dim,m)\\
\midrule
 -1 &p&2p&(1,1),\ (2q-1,1),\ (2q,p-2)\\
 0 &p-1&2p-2&(2q,p-1)\\
 1 &p&2p&(2q,p)\\
\bottomrule
\end{array}
\]

\addtocontents{toc}{\protect\newpage}
\section{Endomorphisms of Kac modules}\label{sec:high}

Fix $2\le r\le q-1$. Write $t=r-1$, $c=\chi(E_t)\ne0$, and put
\[
 \nu=q-1-r=q-2-t,\qquad
 \delta=\min\{p^j\mid j\ge0,\ p^j>\nu\}.
\]
The integer $\delta$ restricts the leading powers of $d$ in
endomorphisms of a Kac module. The ideal
\begin{equation}\label{eq:tail}
 \afr_t=\bigoplus_{k>2t}\g_{[k]}
       =\Span\{E_i\mid i>t\}\oplus\Span\{Y_j\mid j\ge t+1\}
       \ \subseteq\bfr
\end{equation}
has zero character. The two spans are its even and odd parts, respectively.
Its reduced augmentation ideal is nilpotent by
the positive grading. On a simple $\U(\bfr)$-module $S$ we have
\begin{equation}\label{eq:kill}
 \afr_t S=0,\qquad E_t^p|_S=c^p\,\id_S .
\end{equation}
Indeed the common kernel of $\afr_t$ is nonzero and $\bfr$-stable,
and any term $-E_{pt}$ in \eqref{eq:power} has index greater than $t$.
In particular $E_t$ acts invertibly. Throughout the section identify
$S$ with $1\otimes S$ in $I=\I(S)$, and put $s=\dim S$.

\subsection{The first nonzero layer}
Set $G_{-1}=0$. For $0\le j<q$ put
\begin{equation}\label{eq:fil}
 G_{2j}=G_{2j-1}\oplus d^jS,\qquad
 G_{2j+1}=G_{2j}\oplus d^juS .
\end{equation}
Equivalently $G_i=\sum_{l=0}^i u^lS$, since $u^2=d/2$.
The filtration is $\bfr$-stable and every successive quotient is
simple. For homogeneous $x\in\nfr$ and $v\in S$, modulo $G_{i-1}$ we have
\begin{equation}\label{eq:layers}
 h(u^iv)\equiv u^i(h-i/2)v,\qquad
 x(u^iv)\equiv(-1)^{i|x|}u^i xv .
\end{equation}
The first identity follows from $[h,u]=-u/2$. For the second use
$[\nfr,u]\subseteq\bfr$ and induction on $i$. The parity sign and the
scalar shift of $h$ preserve simplicity. The induced action on each
$G_i$ is independent of $\chi(d)$, since the commutations in
\eqref{eq:layers} do not use $d^q$.

For a subalgebra $\mathfrak l$, write
$M^{\mathfrak l}=\{v\in M\mid xv=0\text{ for every }x\in\mathfrak l\}$
for the space of invariant vectors.

\begin{lemma}\label{lem:digit}
If $0\ne w\in I^{\afr_t}$ and $w\in G_l\setminus G_{l-1}$, then
$l=2j$ with $\delta\mid j$. In particular $I^{\afr_t}=S$ if
$\nu\ge p^{n-1}$.
\end{lemma}
\begin{proof}
Write $w=\sum_{i=0}^j d^i(v_i+u w_i)$ with $(v_j,w_j)\ne(0,0)$.
Write $\pi_i$ for the projection onto the coefficient of $d^i$
in the PBW decomposition, ignoring the terms $d^i uS$.
For $z\in\g$ we use
\[
 zd^i=\sum_{\ell=0}^i(-1)^\ell\binom i\ell d^{i-\ell}(\ad d)^\ell z .
\]
Since $Y_{t+1}S=0$ and $Y_{t+1}u+uY_{t+1}=E_t$, this gives
\[
 0=\pi_j(Y_{t+1}w)=E_t w_j .
\]
Indeed only $\ell=t+1$ can produce $u^2=d/2$, with exponent
$i-t<j$. Invertibility of $E_t$ gives $w_j=0$, $v_j\ne0$ and
$l=2j$.

For any power $b=p^a\le\nu$ with $b\le j$, $E_{t+b}\in\afr_t$ and
\[
 E_{t+b}d^i=\sum_{\ell=0}^i(-1)^\ell\binom i\ell
                         d^{i-\ell}E_{t+b-\ell}.
\]
For $\ell<b$ put $k=t+b-\ell>t$. Then $E_kS=Y_kS=0$, so
$E_kuS\subseteq uE_kS+Y_kS=0$. For $\ell>b$ the possible term $E_{-1}=d$ has
$\ell=t+b+1$, so it contributes strictly below exponent $j-b$.
The coefficient of $d^{j-b}S$ is therefore
\begin{equation}\label{eq:digit}
 0=\pi_{j-b}(E_{t+b}w)=(-1)^b\binom jb E_t v_j .
\end{equation}
Writing $j=\sum j_a p^a$, the coefficient of $T^{p^a}$ in
$(1+T)^j=\prod_a(1+T^{p^a})^{j_a}$ is $j_a$ in $\KK$.
All digits with $p^a\le\nu$ vanish, which proves $\delta\mid j$.
If $\nu\ge p^{n-1}$, then $\delta=q$ and $0\le j<q$ forces~$j=0$.
\end{proof}

For $\delta\mid j$ we compensate for the $h$-weight shift in the
layer of index $2j$ by the invertible even operator
\begin{equation}\label{eq:Bj}
 B_j=
 \begin{cases}
 \id_S&\nu>0,\\
 E_t^{\,j(p-1)/2}|_S&\nu=0.
 \end{cases}
\end{equation}
If $\nu>0$, then $p\mid j$. If $\nu=0$, then $t=q-2$,
$[\nfr,E_t]\subseteq\afr_t$ and $[h,B_j]=jB_j$. Thus in both cases
\[
 S\xrightarrow{\cong} G_{2j}/G_{2j-1},\qquad
 v\longmapsto d^j B_jv+G_{2j-1}
\]
is a $\bfr$-isomorphism by \eqref{eq:layers}.

\begin{proposition}\label{prop:first}
Every simple $\bfr$-submodule of $I$ is isomorphic to $S$.
If $W$ is any nonzero $\bfr$-submodule of $I$, then
\[
 \min\{\ell\mid W\cap G_\ell\ne0\}=2j
 \qquad\text{for some }0\le j<q\text{ with }\delta\mid j .
\]
\end{proposition}
\begin{proof}
Let $W$ be any nonzero $\bfr$-submodule of $I$. Put
$\ell=\min\{i\mid W\cap G_i\ne0\}$ and $V=W\cap G_\ell$. Then
\[
 V\cap G_{\ell-1}=0,\qquad
 0\ne V\hookrightarrow G_\ell/G_{\ell-1},\qquad
 V\cong G_\ell/G_{\ell-1}
\]
by simplicity of the layer. Thus $\afr_tV=0$ by \eqref{eq:kill}.
For $0\ne v\in V$ we obtain
\[
 v\in I^{\afr_t}\cap(G_\ell\setminus G_{\ell-1})
 \ \Longrightarrow\ \ell=2j,\quad\delta\mid j
 \ \Longrightarrow\ V\cong G_{2j}/G_{2j-1}\cong S
\]
by Lemma~\ref{lem:digit} and \eqref{eq:Bj}. If $W$ is simple over
$\bfr$, then $W=V\cong S$.
\end{proof}

\subsection{Division of endomorphisms}
The next step uses only the order of the layers and the isomorphism
type of the simple submodules on restriction. We state it for
associative superalgebras. Ordinary algebras and modules are included
by putting them in even degree. We write $\End_A^{\ev}(M)$ for
the parity-preserving $A$-endomorphisms of $M$ and $\id_M$ for
the identity. The $B$-socle is the sum of the simple $B$-submodules.

\begin{theorem}\label{th:division}
Let $B\subseteq A$ be $\KK$-superalgebras with a common identity.
For a finite-dimensional simple $B$-module $V$ put $M=A\otimes_B V$.
Suppose that for some integer $N\ge1$ and some homogeneous $x\in A$ we have
\begin{equation}\label{eq:flag}
 M=\bigoplus_{i=0}^{N-1}x^i V,\qquad
 M_i=\bigoplus_{k=0}^{i}x^k V,\qquad M_{-1}=0,
\end{equation}
where $x^i V$ denotes the image of $v\mapsto x^i\otimes v$,
each such map is injective, and the $M_i$ are $B$-stable with
simple successive quotients. Assume that every simple $B$-submodule
of $M$ is isomorphic to $V$.

Put $C=\End_A^{\ev}(M)$ and
$\deg_x F=\min\{i\mid F(V)\subseteq M_i\}$ for $0\ne F\in C$.
Choose $\Theta$ of least positive degree $\ell_0$, taking
$(\ell_0,\Theta)=(N,0)$ if $C=\KK$. Then $\ell_0\mid N$ and
\begin{equation}\label{eq:chainbasis}
 C=\bigoplus_{k=0}^{N/\ell_0-1}\KK\Theta^k
 \cong\KK[T]/\ideal{P},\qquad
 M\cong C^{\,\ell_0\dim V}\quad\text{as an ungraded $C$-module},
\end{equation}
where $P$ is the minimal polynomial of $\Theta$. The map
$\mathfrak i \mapsto \mathfrak i M$ identifies the ideals of $C$ with the graded
$A$-submodules of $M$. For each root $\alpha$ of $P$,
\[
 L_\alpha=M/(\Theta-\alpha)M,\qquad
 L_\alpha|_B\cong M_{\ell_0-1},\qquad
 \operatorname{soc}_B L_\alpha\cong V .
\]
Here $|_B$ denotes restriction to $B$ and $\operatorname{soc}_B$
denotes the $B$-socle. These $L_\alpha$ give all simple quotients
without repetition.
\end{theorem}

\begin{proof}
Identify $V$ with $M_0$ and put $s=\dim V$. We use
$\Hom_B^{\ev}$ for parity-preserving $B$-linear maps.
For $0\ne F\in C$ of degree $j$, the composite
$V\xrightarrow{F}M_j\twoheadrightarrow M_j/M_{j-1}$ is an
isomorphism. Thus for some invertible linear map $\Delta_F$ on $V$,
\begin{equation}\label{eq:leadF}
 F(x^i v)=x^i F(v)\equiv x^{i+j}\Delta_F v\pmod{M_{i+j-1}}
 \qquad(0\le i<N-j).
\end{equation}
In particular, $\deg_x F=0$ implies $F\in\KK\id_M$ by Schur's
lemma and generation by $V$. For $F,H\ne0$ we have
\begin{equation}\label{eq:adddeg}
 \deg_x(FH)=\deg_x F+\deg_x H
 \quad\text{if }\deg_x F+\deg_x H<N .
\end{equation}

Let $W\ne0$ be an $A$-submodule, and $j$ the least index with
$W\cap M_j\ne0$. Projection gives
\[
 W\cap M_j\xrightarrow{\cong}M_j/M_{j-1}.
\]
Indeed it is injective and its image is nonzero in a simple layer.
By hypothesis $W\cap M_j\cong V$. A $B$-isomorphism
$V\to W\cap M_j$ extends by adjunction to $F\in C$ with image in
$W$. By \eqref{eq:leadF},
\begin{align}
 (N-j)s&\le\dim F(M)\le\dim W\le\dim M-\dim M_{j-1}=(N-j)s,
       \label{eq:rankF}\\
 W&=F(M),\qquad M=M_{j-1}\oplus W\quad\text{over }B.
       \label{eq:split}
\end{align}
In particular, every such first index occurs as an endomorphism
degree. If $C=\KK$, then this proves all assertions with $P=T$.

Suppose $C\ne\KK$. Since $\KK$ is algebraically closed, $\Theta$
has an eigenvalue. For any such $\alpha$ put
$H=\Theta-\alpha\id_M$ and $W=H(M)$. As $0\ne W\ne M$,
its first index $j$ is positive by \eqref{eq:rankF}. We have
$j\le \ell_0$ since $0\ne H(V)\subseteq W\cap M_{\ell_0}$, so $j=\ell_0$ by
minimality. Thus
\begin{equation}\label{eq:eigendiv}
 M=M_{\ell_0-1}\oplus W,\qquad\dim\ker H=\ell_0 s.
\end{equation}
By \eqref{eq:leadF}, $H$ is injective on $M_i$ for $i<N-\ell_0$.
Since $\dim(W\cap M_{\ell_0+i})=\dim M_{\ell_0+i}-\dim M_{\ell_0-1}$, we obtain
\begin{equation}\label{eq:inverse}
 H_i=H|_{M_i}:M_i\xrightarrow{\cong} W\cap M_{\ell_0+i}
 \quad\text{over }B\qquad(0\le i<N-\ell_0).
\end{equation}
Let $\pi:M\to M_{\ell_0-1}$ be projection along $W$.
Minimality and adjunction give
\[
 \Hom_B^{\ev}(V,M_{\ell_0-1})
 \cong\{F\in C\mid F(V)\subseteq M_{\ell_0-1}\}=\KK\id_M.
\]
For $\deg_x F=j\ge \ell_0$ we therefore have $\pi F|_V=\beta\id_V$
with $\beta\in\KK$. In particular,
\[
 (F-\beta\id_M)(V)\subseteq \ker\pi\cap M_j
    =W\cap M_j=H(M_{j-\ell_0}).
\]
By \eqref{eq:inverse} the $B$-map
$H_{j-\ell_0}^{-1}(F-\beta\id_M)|_V$ extends by adjunction to $\widetilde F\in C$.
Its leading coefficient is nonzero by \eqref{eq:leadF}. Since $V$
generates $M$, we obtain
\begin{equation}\label{eq:divide}
 F=\beta\id_M+H \widetilde F,\qquad \deg_x \widetilde F=j-\ell_0 .
\end{equation}
Iteration proves $C=\KK[\Theta]$ and $\ell_0\mid\deg_x F$ for every
nonzero $F$. If $k$ is the first index of $\ker H$, then
\[
 (N-k)s=\dim\ker H=\ell_0 s
 \ \Longrightarrow\ k=N-\ell_0,\qquad
 \ell_0\mid k\ \Longrightarrow\ \ell_0\mid N.
\]
Here we used \eqref{eq:rankF} and the occurrence of $k$ as a degree.
For $0\le k<N/\ell_0$, \eqref{eq:adddeg} gives $\deg_x\Theta^k=k\ell_0$.
Iterating \eqref{eq:divide} writes every nonzero $F$ as a polynomial
in $H$ of degree $\deg_x F/\ell_0<N/\ell_0$. Thus these powers of $\Theta$
are linearly independent and span $C$. For a homogeneous
basis $(v_l)$ of $V$ the vectors
\[
 \Theta^k x^i v_l\qquad(0\le k<N/\ell_0,\ 0\le i<\ell_0,\ 1\le l\le s)
\]
form a triangular basis with leading layers $k\ell_0+i$, proving freeness.

By \eqref{eq:split} each nonzero submodule is $F(M)=(CF)M$.
Freeness gives $\mathfrak i M\subseteq \mathfrak i' M$ exactly when $\mathfrak i \subseteq \mathfrak i'$.
The maximal ideals of $C$ thus give all simple quotients.
By \eqref{eq:eigendiv}, $L_\alpha|_B\cong M_{\ell_0-1}$. Its socle is
a single copy of $V$ by the hypothesis and the Hom calculation
above. Hence $\dim\Hom_A^{\ev}(M,L_\alpha)=1$ by adjunction.
If $L_\alpha\cong L_\beta$, the two quotient maps, after identification
of the targets, differ by a nonzero scalar. Hence
\[
 (\Theta-\alpha)M=(\Theta-\beta)M
 \ \Longrightarrow\ (\alpha-\beta)M\subseteq(\Theta-\alpha)M\ne M
 \ \Longrightarrow\ \alpha=\beta .\qedhere
\]
\end{proof}

\noindent\emph{The restriction hypothesis.}
At height $-1$ the line $\KK u v_0\subset Z_0(0)$ is killed by
$\nfr$ and has weight $-1/2$, whereas the inducing line has weight
zero. The proper submodule in \eqref{eq:seq0} cannot be the image
of an endomorphism. Indeed, the simple head of $Z_0(0)$ is $\KK$, so
\[
 \Hom_{\g}^{\ev}\bigl(Z_0(0),\Pi L_0(-1/2)\bigr)=0 .
\]

\subsection{The polynomial and its roots}
Apply Theorem~\ref{th:division} with
\[
 (A,B,V,M,x,N)=(\U(\g),\U(\bfr),S,I,u,2q).
\]
The hypotheses follow from \eqref{eq:fil}, \eqref{eq:layers} and
Proposition~\ref{prop:first}. For this fixed $S$ abbreviate $C_S=\End_\g^{\ev}(I)$ to $C$.
For $0\ne F\in C$, $F(S)$ is simple over $\bfr$ and lies in
$I^{\afr_t}$. Hence every nonzero vector of $F(S)$ first occurs
in the same layer, of index $\deg_u F=2j$ with $\delta\mid j$
by Lemma~\ref{lem:digit}.
Set $\deg_d F=j$. By \eqref{eq:Bj} and Schur's lemma its leading
map is a nonzero scalar multiple of $v\mapsto d^j B_jv$.
Consequently, with $\ell_0$ as in Theorem~\ref{th:division},
\[
 \begin{gathered}
 \ell_0=2a,\qquad \delta\mid a\quad\text{and}\quad a\mid q,\\
 \Theta(v)\equiv d^a B_a v\pmod{G_{2a-1}}\qquad(a<q),
 \end{gathered}
\]
where we have normalized $\Theta$ by a scalar. If $C=\KK$, then
$a=q$ and $\Theta=0$. Since $q=p^n$, $a=a_S$ is a power of
$p$. The triangular basis in the proof of \eqref{eq:chainbasis}
contains $as$ even and $as$ odd $C$-generators, since $u$ is odd
and $0\le i<2a$. Thus $I\cong C^{as}\oplus\Pi C^{as}$ over $C$.

Write $m=m_S=q/a$ and define
\begin{equation}\label{eq:polynomial}
 \Theta^m|_S=\sum_{j=0}^{m-1}c_j\Theta^j|_S,\qquad
 P_S(T)=T^m-\sum_{j=0}^{m-1}c_jT^j.
\end{equation}
These coefficients are unique since $S$ generates $I$. If $a=q$, then
$P_S=T$. Otherwise two choices of normalized $\Theta$
differ by a scalar, so the variable is determined up to translation.

For each root $\alpha$ of $P_S$ put
\[
 L(S,\alpha)=I/(\Theta-\alpha)I .
\]
We call a module \emph{uniserial} if its submodules are totally
ordered by inclusion.

\begin{corollary}\label{cor:lattice}
The correspondence $\mathfrak i \mapsto \mathfrak i I$ is a lattice isomorphism from ideals
of $C=\KK[T]/\ideal{P_S}$ to graded $\g$-submodules of $I$. For every monic
divisor $f\mid P_S$,
\begin{equation}\label{eq:divdim}
 \sdp\bigl(I/f(\Theta)I\bigr)=\sdpair{as\deg f}{as\deg f} .
\end{equation}
The head of $I$ contains one copy of each $L(S,\alpha)$.
For each root $\alpha$ let $e_\alpha=\operatorname{ord}_\alpha P_S$
be its multiplicity. The corresponding primary summand $I_\alpha$
is uniserial of length $e_\alpha$. The composition
length and Loewy length of $I$ are respectively
\[
 \operatorname{len}(I)=\sum_\alpha e_\alpha=q/a,\qquad
 \operatorname{LL}(I)=\max_\alpha e_\alpha .
\]
\end{corollary}
\begin{proof}
The lattice assertion follows from Theorem~\ref{th:division}.
As graded $C$-modules we have
\[
 I/f(\Theta)I\cong
  (\KK[T]/\ideal{f})^{as}\oplus\Pi(\KK[T]/\ideal{f})^{as},
\]
which gives \eqref{eq:divdim}. Writing
$C_\alpha=\KK[T]/\ideal{(T-\alpha)^{e_\alpha}}$ and $z=T-\alpha$, we get
\[
 C\cong\prod_\alpha C_\alpha,\qquad
 z^{e_\alpha}C_\alpha=0,\qquad
 z^{i+1}C_\alpha\subsetneq z^i C_\alpha\quad(0\le i<e_\alpha).
\]
Let $I_\alpha$ be the summand cut out by the identity of $C_\alpha$.
The displayed powers exhaust the ideals of each local factor.
For $0\le i<e_\alpha$, multiplication by $z^i$ gives
\[
 L(S,\alpha)\cong I_\alpha/zI_\alpha
   \xrightarrow{\cong}z^iI_\alpha/z^{i+1}I_\alpha,\qquad
 \bar w\longmapsto\overline{z^i w}.
\]
Indeed $z$ is invertible on the other summands and $I_\alpha$ is
free over $C_\alpha$. The lattice correspondence gives precisely
one chain in $I_\alpha$. Its radical and socle series satisfy,
for $0\le j\le e_\alpha$,
\[
 \operatorname{rad}^j I_\alpha=z^j I_\alpha,\qquad
 \operatorname{soc}^j I_\alpha=z^{e_\alpha-j} I_\alpha .
\]
Each layer is simple. In $I=\bigoplus_\alpha I_\alpha$ the lengths
add, while $\operatorname{rad}^j I=0$ first holds at
$j=\max_\alpha e_\alpha$.
\end{proof}

\begin{proposition}\label{prop:separation}
Each $L(S,\alpha)$ has $\bfr$-socle $S$, and these quotients, for all
$S$ and distinct roots $\alpha$, give precisely the simple classes
up to isomorphism. Moreover $L(S,\alpha)$ is isomorphic to its
parity reversal if and only if $S$ is.
\end{proposition}
\begin{proof}
Theorem~\ref{th:division} gives the socle and distinguishes the
roots for a fixed $S$. Taking $\bfr$-socles therefore gives
\[
 L(S,\alpha)\cong L(S',\beta)\ \Longrightarrow\ S\cong S'.
\]
After identifying the inducing modules, use the same $\Theta$
for both quotients. Then $\alpha=\beta$. Exhaustion follows
from \eqref{eq:surj}.

Suppose $S\cong\Pi S$. Normalize the corresponding odd map
commuting with the action by $J^2=1$ and extend it by
$J(x\otimes v)=x\otimes Jv$. For $a<q$, $JB_a=B_aJ$ gives
\[
 (J\Theta J^{-1}-\Theta)S\subseteq G_{2a-1}
 \ \Longrightarrow\ J\Theta J^{-1}=\Theta+\beta\id_I
 \ \Longrightarrow\ \Theta=\Theta+2\beta\id_I .
\]
Hence $\beta=0$. For $a=q$ we have $\Theta=0$. Thus $J$ descends
to each quotient. The converse follows by taking $\bfr$-socles.
\end{proof}

\begin{corollary}\label{th:shift}
For $2\le r\le q-1-p^{n-1}$ induction and $M\mapsto M^{\afr_t}$
are inverse on simple classes and commute with parity reversal.
\end{corollary}
\begin{proof}
Here $\delta=q$, so $a=q$ and $I$ is simple.
Lemma~\ref{lem:digit} gives $I^{\afr_t}=S$.
\end{proof}

\subsection{The image on all Kac modules}
Fix $\chi$ and recall that $\A=\U(\g)^\#$ and $\B=\U(\bfr)^\#$.
We write $\operatorname{Ann}$ for the annihilator of a module and
$\operatorname{Jac}$ for the Jacobson radical of an algebra.
For a ring $C$, $\Mat_k(C)$ denotes the algebra of $k\times k$
matrices over $C$.
Write $\mathcal T$ for a set of representatives of the simple
$\B$-modules up to isomorphism, and set
\[
 \mathcal I=\bigoplus_{S\in\mathcal T}\I(S),\qquad N_S=2a_S\dim S.
\]

\begin{theorem}\label{th:image}
For $2\le r\le q-1$ the action induces an isomorphism
\begin{equation}\label{eq:image}
 \A/\operatorname{Ann}_{\A}(\mathcal I)
 \ \xrightarrow{\cong}\
 \prod_{S\in\mathcal T}\End_{C_S}(\I(S))
 \ \cong\ \prod_{S\in\mathcal T}\Mat_{N_S}\big(\KK[T]/\ideal{P_S}\big).
\end{equation}
Here $\End_{C_S}$ denotes all $C_S$-linear endomorphisms of the
underlying module, with no parity restriction.
The annihilator lies in the Jacobson radical of $\A$.
\end{theorem}
\begin{proof}
Let $\mathcal R$ be the image of $\A$ in the product on the right. Decompose
each $C_S$ into local factors indexed by $\tau=(S,\alpha)$, where
$P_S(\alpha)=0$. With $z_\tau=T-\alpha$ and $e_\tau$ the root
multiplicity, write
\[
 C_\tau=\KK[z_\tau]/\ideal{z_\tau^{e_\tau}},\quad
 M_\tau=C_\tau\otimes_{C_S}\I(S),\quad
 \mathcal E=\prod_\tau\End_{C_\tau}(M_\tau),\quad
 \mathcal J=\prod_\tau z_\tau\End_{C_\tau}(M_\tau).
\]
By Theorem~\ref{th:division}, $M_\tau$ is free of rank $N_S$.
Its reduction modulo $\ideal{z_\tau}$ is $L(S,\alpha)$. These simple
modules are pairwise nonisomorphic by Proposition~\ref{prop:separation}.
Artin--Wedderburn theory over $\KK$ therefore gives
\[
 \mathcal R\longrightarrow\mathcal E/\mathcal J
      =\prod_\tau\End_{\KK}(L(S,\alpha))\quad\text{surjective}.
\]
The kernel $\mathfrak j=\mathcal R\cap\mathcal J$ is nilpotent, hence $\mathfrak j=\operatorname{Jac}(\mathcal R)$.

By Corollary~\ref{cor:lattice}, $z_\tau M_\tau$ is the unique maximal
$\mathcal R$-submodule of $M_\tau$. Since $M_\tau/\mathfrak j M_\tau$ is semisimple
and $\mathfrak j$ kills the simple quotient, we get
\[
 \mathfrak j M_\tau=z_\tau M_\tau,\qquad \mathfrak j^iM_\tau=z_\tau^iM_\tau\quad(i\ge1).
\]
The second equality follows inductively from
$\mathfrak j(z_\tau^iM_\tau)=z_\tau^i \mathfrak j M_\tau$.
For each $i\ge1$ let $U_i$ be the image of $\mathfrak j^i$ in the layer
\[
 \mathcal J^i/\mathcal J^{i+1}
   \cong\bigoplus_{e_\tau>i}\Mat_{N_S}(\KK).
\]
The surjection from $\mathcal R$ makes $U_i$ a
bimodule over $\mathcal E/\mathcal J$. If the $\tau$-projection
were zero for $i<e_\tau$, then we would have
\[
 z_\tau^i M_\tau=\mathfrak j^i M_\tau\subseteq z_\tau^{i+1}M_\tau
       \subsetneq z_\tau^i M_\tau .
\]
The central idempotents separate the summands, each simple as a
bimodule. Hence
\[
 U_i=\mathcal J^i/\mathcal J^{i+1},\quad
 \mathcal J^i=\mathfrak j^i+\mathcal J^{i+1}
 \quad\Longrightarrow\quad
 \mathcal J=\mathfrak j,\quad \mathcal E=\mathcal R ,
\]
by descending induction from the nilpotence index of $\mathcal J$.

Finally every simple $\A$-module is a quotient of $\mathcal I$,
so its annihilator contains $\operatorname{Ann}_{\A}(\mathcal I)$.
\end{proof}

\subsection{Lifts and variation of \texorpdfstring{$\chi(d)$}{chi(d)}}
For each power $b$ of $p$ satisfying $\delta\le b\le q/p$, in
increasing order, solve
\begin{equation}\label{eq:solve}
 \phi(v)=d^b B_b v+\sum_{i=0}^{2b-1}u^i \Xi_i v,\qquad
 x\phi(v)=\phi(xv)\quad(x\in\bfr),
\end{equation}
where $\Xi_i\in\End_{\KK}(S)$ has parity $i\bmod 2$. These are linear equations in
the entries of the $\Xi_i$. By adjunction a solution extends to an
endomorphism of $u$-degree $2b$. Conversely, an endomorphism of that
degree restricts to such a solution after scalar normalization.
Thus the least solvable $b$ is $a$ by Theorem~\ref{th:division}.
If the list is empty or all tests fail, then $a=q$. Given a solution
at $a$, use $\Theta(u^i v)=u^i\phi(v)$
and \eqref{eq:polynomial}. Thus the degree of the sole polynomial
to factor for $S$ is at most $q/\delta$.

For a simplicity test alone there is a single system. If $\delta=q$,
then the module is simple. For $\delta\le q/p$ and a power $b$ of $p$
with $\delta\le b<q$, we have
\begin{equation}\label{eq:single}
 \eqref{eq:solve}\text{ is solvable at }b
 \quad\Longleftrightarrow\quad a\mid b
 \quad\Longleftrightarrow\quad a\le b .
\end{equation}
Indeed the forward implication follows from \eqref{eq:divide},
and in the reverse direction $\Theta^{b/a}$ has leading coefficient
$B_a^{b/a}=B_b$. Taking $b=q/p$ tests reducibility for every $n$.

\begin{corollary}\label{cor:shift}
Fix $\chi|_{\bfr_{\ev}}$ and $S$. The integer $a$ is independent of
$\xi=\chi(d)$. If $a<q$ and the same solution of \eqref{eq:solve}
is used for every $\xi$, then the resulting polynomials satisfy
\begin{equation}\label{eq:translate}
 P_{S,\xi}(T)=P_{S,0}(T)-\gamma\,\xi^q,\qquad
 \gamma=\begin{cases}1& r<q-1,\\ c^{q(p-1)/2}& r=q-1.\end{cases}
\end{equation}
\end{corollary}
\begin{proof}
The PBW commutations in \eqref{eq:layers} do not involve $d^q$.
Thus the $\bfr$-action and \eqref{eq:solve} are independent of $\xi$.
Identify the PBW spaces and write $\Theta_\xi$ for the lift.
Its leading term has $u$-degree $2a$. Since $2am=2q$, any product
of $m$ terms involving a lower term has $u$-degree at most $2q-1$.
Consequently
\begin{align*}
 \Theta_\xi^j|_S&=\Theta_0^j|_S &&(0\le j<m),\\
 (\Theta_\xi^m-\Theta_0^m)|_S&=\xi^q B_a^m,\qquad
 B_a^m=\begin{cases}
 \id_S&\nu>0,\\
 E_t^{q(p-1)/2}|_S=c^{q(p-1)/2}\id_S&\nu=0 .
 \end{cases}
\end{align*}
Thus $P_{S,0}(\Theta_\xi)|_S=\gamma\xi^q\id_S$.
Uniqueness in \eqref{eq:polynomial} proves \eqref{eq:translate}.
\end{proof}

\begin{corollary}\label{cor:variation}
Fix $S$ and $\chi|_{\bfr_{\ev}}$ with $a<q$. Write
$P_{S,0}(T)=P_*(T^\sigma)$, where $\sigma$ is the largest power of $p$
dividing all positive exponents with nonzero coefficient. Set
$h_0=\deg P_*=m/\sigma$. Outside at most $\deg P_*'$ values of $\xi$,
the module $\I(S)$ has $h_0$ distinct simple quotients and is a
direct sum of $h_0$ uniserial modules of length $\sigma$.
For every $\xi$ and every root $\alpha$ of $P_{S,\xi}$, the
multiplicity of $L(S,\alpha)$ is
\[
 e_\alpha=\sigma\,\operatorname{ord}_{X=\alpha^\sigma}
                    \big(P_*(X)-\gamma\xi^q\big).
\]
\end{corollary}
\begin{proof}
By maximality of $\sigma$ we have $P_*'\ne0$. A multiple root of
$P_*(X)-\gamma\xi^q$ must be a zero $\beta$ of $P_*'$ with
$\gamma\xi^q=P_*(\beta)$. Each such $\beta$ determines only one $\xi$,
since $\KK$ is perfect and $\gamma\ne0$. Substituting $X=T^\sigma$
replaces each factor $X-\beta$ by $(T-\beta^{1/\sigma})^\sigma$.
Apply \eqref{eq:translate} and Corollary~\ref{cor:lattice}.
\end{proof}

\begin{example}\label{ex:evenW}
Theorem~\ref{th:division} also applies to the ordinary Zassenhaus
algebra $\mathfrak w=W(1;n)$. We use the central powers in \eqref{eq:red}
on $\mathfrak w$ and the same height $2\le r\le q-1$. For background on
representations and blocks of $\mathfrak w$ see \cite{Shu98,SJ}.
Put $B_{\mathfrak w}=\U(\mathfrak w_{\ge0})$, where $\mathfrak w_{\ge0}=\Span\{E_i\mid i\ge0\}$.
For a simple ordinary $B_{\mathfrak w}$-module $V$, set
\[
 M=\U(\mathfrak w)\otimes_{B_{\mathfrak w}} V=\bigoplus_{i=0}^{q-1}d^iV,\qquad
 M_j=\bigoplus_{i=0}^j d^iV .
\]
Modulo $M_{j-1}$, $h$ acts on $d^jV$ by $h-j$ and each $E_i$
with $i>0$ acts by $E_i$ on the coefficient. Hence the layers
are simple. As in \eqref{eq:kill}, the positive grading gives
$E_i V=0$ for $i>t$ and $E_t^p|_V=c^p\id_V$.
The same relations hold on every simple $B_{\mathfrak w}$-submodule of $M$.
For a simple $B_{\mathfrak w}$-submodule first meeting $M_j$, choose
$w=\sum_{i=0}^j d^i v_i$ in it with $v_j\ne0$. For every
$p$-power $b\le\min(j,\nu)$ the calculation of \eqref{eq:digit} gives
\[
 0=\pi_{j-b}(E_{t+b}w)=(-1)^b\binom jb E_t v_j,
 \qquad\text{hence }\delta\mid j .
\]
Here $\pi_{j-b}$ extracts the coefficient of $d^{j-b}$, as in Lemma~\ref{lem:digit}.
For $\nu>0$ we get $p\mid j$. For $\nu=0$ we have
$[h,E_t^{j(p-1)/2}]=j E_t^{j(p-1)/2}$ and $[E_i,E_t]=0$ for $i>0$.
In both cases $v\mapsto d^j B_jv+M_{j-1}$, with \eqref{eq:Bj}
interpreted on $V$, identifies $V$ with the layer.
Thus \eqref{eq:flag} applies with $x=d$, $N=q$.
The submodules of $M$ correspond to the monic divisors of one
polynomial of degree $q/\ell_0$, where $\ell_0$ is the least positive
endomorphism degree, or $q$ in the scalar case. In particular
$\delta\mid \ell_0$ and $\ell_0\mid q$. Thus $M$ is simple if $\delta=q$.
\end{example}

\section{Induction and Kac module lengths}\label{sec:data}

Proposition~\ref{prop:separation} reduces the classification to
finding the simple $\U(\bfr)$-modules $S$ and the roots of $P_S$.
We first construct $S$ recursively along codimension-one ideals.
We then compute the lengths of the Kac modules for explicit
families of characters.

\subsection{Induction along codimension-one ideals}
Order the homogeneous generators of $\bfr$ by their degrees
$0,1,\ldots,2q-3$. The span of those of degree at least $j$ is an ideal
of $\bfr$. Thus we can start with the zero algebra and adjoin one
generator at a time in decreasing order. At every step write
$\mathfrak l=\mathfrak a+\KK x$, where $\mathfrak a$ is the previous
ideal. For $x$ even write its reduced relation as
\[
 x^p=\alpha_x x+w+\gamma_x,\qquad w\in\mathfrak a_{\ev},\quad
 \gamma_x=\chi(x)^p.
\]
Here $\alpha_x=1$ for $h$ and $\alpha_x=0$ otherwise. For odd $x$ we
have $x^2=w=[x,x]/2\in\mathfrak a_{\ev}$.

\begin{proposition}\label{prop:recursion}
Start with the two parity choices of the trivial module of $0$.
For each simple module $(V,\rho)$ of $\U(\mathfrak a)$ obtained at a
step, solve for an operator $\mathsf{T}$ of parity $|x|$ using the linear
equations
\begin{equation}\label{eq:extension}
 \mathsf{T}\rho(y)-(-1)^{|x||y|}\rho(y)\mathsf{T}=\rho([x,y])
\end{equation}
for all $y$ in a homogeneous basis of $\mathfrak a$. Keep the
solutions satisfying the corresponding power relation
\begin{equation}\label{eq:powerT}
 \begin{cases}
 \mathsf{T}^p=\alpha_x \mathsf{T}+\rho(w)+\gamma_x\id & \text{if }x\text{ is even},\\
 \mathsf{T}^2=\rho(w) & \text{if }x\text{ is odd}.
 \end{cases}
\end{equation}
If solutions exist, then each gives an extension of $V$ with $x$
acting by $\mathsf{T}$. If no solution exists, then induction gives the simple
module $\U(\mathfrak l)\otimes_{\U(\mathfrak a)}V$. Remove duplicates by
the test $\Hom_{\mathfrak l}^{\ev}(V_1,V_2)\ne0$ for simple candidates.
This procedure gives exactly the simple classes at each step.
An extension preserves the dimension. Induction multiplies it
by $p$ for even $x$ and by $2$ for odd $x$.
\end{proposition}
\begin{proof}
The difference $J_{\mathrm{s}}$ of two solutions of
\eqref{eq:extension} satisfies
\[
 J_{\mathrm{s}}=\mathsf{T}-\mathsf{T}_0,\qquad J_{\mathrm{s}}\rho(y)=(-1)^{|x||y|}\rho(y)J_{\mathrm{s}} .
\]
A nonzero $J_{\mathrm{s}}$ is invertible by simplicity. For odd $x$, if such
a nonzero $J_{\mathrm{s}}$ exists, then $J_{\mathrm{s}}^2\in \KK^\times\id$, and any other
difference is a multiple of $J_{\mathrm{s}}$
by Schur's lemma. In this case the equation
\[
 \mathsf{T}_0^2-\rho(w)+b(\mathsf{T}_0J_{\mathrm{s}}+J_{\mathrm{s}}\mathsf{T}_0)+b^2J_{\mathrm{s}}^2=0
\]
therefore gives at most two extensions when $J_{\mathrm{s}}$ exists. If the difference
space is zero, then only $\mathsf{T}_0$ needs to be tested. For even $x$ put
$\mathcal P_x(\mathsf{T})=\mathsf{T}^p-\alpha_x \mathsf{T}-\rho(w)-\gamma_x\id$. Then
\begin{align*}
 [\mathcal P_x(\mathsf{T}_0),\rho(y)]
  &=\rho\big((\ad x)^py-\alpha_x[x,y]-[w,y]\big)=0,\\
 \mathcal P_x(\mathsf{T}_0+b\id)&=(\beta+b^p-\alpha_x b)\id,\qquad \mathcal P_x(\mathsf{T}_0)=\beta\id .
\end{align*}
The scalar equation has a root in $\KK$. Thus every even linear
solution can be adjusted to satisfy \eqref{eq:powerT}.

Set $N=\U(\mathfrak l)\otimes_{\U(\mathfrak a)}V$. Every simple
$\U(\mathfrak l)$-module is a quotient of some $N$ by adjunction.
For odd $x$, PBW gives $N=V\oplus xV$ as a vector space and
$N/V\cong\Pi V$ over $\mathfrak a$. Explicitly,
\[
 y\overline{xv}=(-1)^{|y|}\overline{x\rho(y)v},\qquad
 \overline{xv}\longmapsto(-1)^{|v|}\Pi v .
\]
If $0\ne N^{\prime}\subsetneq N$ is
a submodule, then simplicity of $V$ and $N/V$ over $\mathfrak a$ gives
\[
 N^{\prime}\cap V=0,\qquad (N^{\prime}+V)/V=N/V,\qquad
 V\xrightarrow{\cong}N/N^{\prime}\quad\text{over }\mathfrak a .
\]
Thus each proper nonzero quotient is an extension on $V$, and
conversely each extension is such a quotient.

Let $x$ be even. Suppose $N$ has a nonzero proper submodule $N^{\prime}$,
and let $a$ be the least degree for which
$N^{\prime}\cap \sum_{i=0}^a x^i V\ne0$. Then $1\le a<p$.
Projection to the coefficient of $x^a$ gives an
$\mathfrak a$-isomorphism of this intersection onto $V$. Its inverse
has the form
\[
 v\longmapsto x^av+x^{a-1}Lv+\text{terms of degree at most }a-2.
\]
Writing $N_j=\sum_{i=0}^j x^iV$ and $N_{-1}=0$, for
$y\in\mathfrak a$ we have
\begin{align*}
 y(x^av+x^{a-1}Lv)&\equiv
 x^a\rho(y)v+x^{a-1}\big(\rho(y)L-a\rho([x,y])\big)v
                 \pmod{N_{a-2}},\\
 L\rho(y)&=\rho(y)L-a\rho([x,y]).
\end{align*}
Hence $\mathsf{T}=-L/a$ solves \eqref{eq:extension}. This proves simplicity
in the absence of extensions. Given an extension, fix its
operator $\mathsf{T}_0$. On a simple quotient $M$ of $N$, let $x_M$ denote the action of $x$.
Put $\mathcal L=\Hom_{\mathfrak a}^{\ev}(V,M)$ and
$\mathcal T_x(f)=x_M f-f\mathsf{T}_0$. By adjunction $\mathcal L\ne0$.
For $f\in \mathcal L$ equation \eqref{eq:extension} gives
\[
 \mathcal T_x(f)\rho(y)-y_M \mathcal T_x(f)=[x,y]_M f-f\rho([x,y])=0 .
\]
Choose $0\ne f\in \mathcal L$ with $\mathcal T_x(f)=bf$. Then
\[
 x_Mf=f(\mathsf{T}_0+b\id),\qquad
 \ker f=0,\qquad 0\ne f(V)\subseteq M,\qquad \mathfrak l f(V)\subseteq f(V).
\]
Thus $f(V)=M$ and $x$ acts via $\mathsf{T}_0+b\id$ on $V$. The dimensions follow from PBW.
\end{proof}

\begingroup
\setlength{\abovedisplayskip}{12pt plus 2pt minus 4pt}
\setlength{\belowdisplayskip}{12pt plus 2pt minus 4pt}
\setlength{\abovedisplayshortskip}{4pt plus 2pt}
\setlength{\belowdisplayshortskip}{9pt plus 2pt minus 2pt}
\begin{corollary}\label{cor:number}
For fixed $\chi$ the positive subalgebra $\nfr$ has one simple
reduced module $V$ up to parity. Write $\rho_V$ for its action. The number of simple
$\U(\bfr)$-modules up to parity is either $1$ or $p$, and they
all have the same total dimension. More precisely, the number is $p$
if the even equation
\begin{equation}\label{eq:h-extend}
 [H_V,\rho_V(x)]=\rho_V([h,x])
\end{equation}
holds for all $x\in\nfr$ for some even $H_V$, and $1$ otherwise. If $r\ge2$ and $p\nmid(r-1)$,
then it is $1$.
\end{corollary}
\begin{proof}
At a positive even step in Proposition~\ref{prop:recursion},
$\alpha_x=0$. Two extensions differ by $b\id$, with
$(\mathsf{T}+b)^p-\mathsf{T}^p=b^p\id=0$, so $b=0$. At an odd step, distinct
extensions $\mathsf{T},\mathsf{T}+J_{\mathrm{s}}$ satisfy
\[
 J_{\mathrm{s}}\rho(y)=(-1)^{|y|}\rho(y)J_{\mathrm{s}},\qquad
 (\mathsf{T}+J_{\mathrm{s}})^2=\mathsf{T}^2\ \Longrightarrow\ J_{\mathrm{s}}\mathsf{T}=-(\mathsf{T}+J_{\mathrm{s}})J_{\mathrm{s}} .
\]
Thus $v\mapsto(-1)^{|v|}\Pi J_{\mathrm{s}}v$ is an isomorphism
from the first extension onto the parity reversal of the second.
If no extension exists, then induction is the only choice. Starting
from $0$ proves uniqueness up to parity for $\nfr$.

Suppose \eqref{eq:h-extend} is solvable. Normalize $H_V$ by the power
relation. The complete list of extensions is
\[
 H_{V,b}=H_V+b\id_V,\qquad b^p-b=0 .
\]
An isomorphism restricts to a scalar on $V$, hence fixes $b$. For an
odd superintertwiner $J_{\mathrm{s}}$ giving an isomorphism up to parity,
$J_{\mathrm{s}}^2\in \KK^\times\id_V$ gives
\[
 J_{\mathrm{s}}H_{V,b}J_{\mathrm{s}}^{-1}=H_{V,b'}\quad\Longrightarrow\quad
 H_{V,b}=J_{\mathrm{s}}^2H_{V,b}J_{\mathrm{s}}^{-2}=H_{V,b}+2(b'-b)\id_V .
\]
Thus $b=b'$. The construction commutes with parity reversal
at each step. By PBW the two possibilities are
\[
 (\text{number of classes up to parity},\dim S)=
 \begin{cases}
 (p,\dim V)&\text{if \eqref{eq:h-extend} is solvable},\\
 (1,p\dim V)&\text{otherwise}.
 \end{cases}
\]
For the last assertion assume $r\ge2$ and put $t=r-1$ and
$c=\chi(E_t)$. As in \eqref{eq:kill}, $\afr_t V=0$. Since
$[\nfr,E_t]\subseteq\afr_t$ and $E_t^p=c^p$ on $V$,
Schur's lemma yields $\rho_V(E_t)=c\id_V$. Thus
\[
 \eqref{eq:h-extend}\ \Longrightarrow\
 0=[H_V,c\id_V]=\rho_V([h,E_t])=tc\id_V
 \ \Longrightarrow\ p\mid t .\qedhere
\]
\end{proof}

In particular, if $\mathcal S$ contains one representative of each
inducing class up to parity, then the number of simple $\g$-classes up to
parity at $r\ge2$ is
\begin{equation}\label{eq:count}
 \sum_{S\in\mathcal S}\bigl|\{\alpha\in\KK\mid P_S(\alpha)=0\}\bigr|
 \ \le\ |\mathcal S|\,q/\delta .
\end{equation}
Indeed the parity operation transports the inducing module and its
quotients, and Proposition~\ref{prop:separation} treats the
self-associate case.
\par\endgroup

\subsection{Nonvanishing complementary brackets}
Let $2\le r\le q-1$, $t=r-1$, $c=\chi(E_t)$ and $m_r=\lfloor r/2\rfloor$.
Consider the conditions
\begin{equation}\label{eq:pairs}
 \binom ri-\binom r{i+1}\ne0\quad(0\le i<m_r),\qquad
 \binom rj\ne0\quad(1\le j\le m_r)
 \quad\text{in } \KK .
\end{equation}
The two families are exactly the coefficients of $E_t$ in
$[E_{t-i},E_i]$ and $[Y_{r-j},Y_j]$, respectively. They are all
nonzero when $2\le r<p$, since the first difference is
$\binom ri(2i+1-r)/(i+1)$. They are also nonzero for $r=p^a-1$,
by $\binom{p^a-1}i=(-1)^i$ in $\KK$. At $r=1$ both tests would be
vacuous, but the $p$ roots of $\lambda^p-\lambda=\chi(h)^p$ give
$p$ distinct inducing lines up to parity.

\begin{proposition}\label{prop:polar}
If $2\le r\le q-1$ and \eqref{eq:pairs} holds, then there is
a unique simple $\U(\bfr)$-module
$S$ up to parity. Its total dimension is $(2p)^{m_r}$. It is isomorphic
to its parity reversal exactly when $r$ is even.
\end{proposition}
\begin{proof}
Use the subalgebra
\[
 \pfr=\Span\{E_i\mid i\ge m_r\}\oplus\Span\{Y_j\mid j\ge m_r+1\}.
\]
It has a one-dimensional even reduced module $\KK_\chi$ given by
$E_i\mapsto\chi(E_i)$ and $Y_j\mapsto0$. Indeed the bracket of two
different even generators has index at least $2m_r+1>t$, the odd
brackets have index at least $2m_r+1$, and $pi>t$ for $i\ge m_r$.
Put
\[
 S=\U(\bfr)\otimes_{\U(\pfr)} \KK_\chi,\qquad v=1\otimes 1 .
\]
Here and below $\U(\pfr)$ uses the same even power relations.
In increasing degree the PBW complement consists of the ordered pairs
\begin{equation}\label{eq:complement}
 (E_i,Y_{i+1})\qquad(0\le i<m_r),\qquad E_0=h .
\end{equation}
Thus $\dim S=p^{m_r}2^{m_r}$. The ideal $\afr_t$
annihilates $S$ since it annihilates $v$ and is an ideal of $\bfr$.

For a module $M$ killed by $\afr_t$, write
\[
 M^{\pfr,\chi}=\{w\mid E_iw=\chi(E_i)w\ (i\ge m_r),\
                         Y_jw=0\ (j\ge m_r+1)\}.
\]
This space is nonzero for $M\ne0$. In $\bfr/\afr_t$ the images of
$\pfr$ supercommute, and the shifted even operators have $p$th
power zero. Their products with the square-zero odd generators
therefore form a nilpotent augmentation ideal.

We compute $S^{\pfr,\chi}$. First $E_t$ commutes with all positive
generators modulo $\afr_t$ and $E_t h=(h-t)E_t$. On a vector with
highest $h$-power $a>0$, the top difference under $E_t-c$ has
coefficient $-atc$ times its leading coefficient, since
\[
 (E_t-c)h^a w=c\big((h-t)^a-h^a\big)w
 \quad\text{if }E_tw=cw .
\]
Here $a<p$ and $t\ne0$ in $\KK$ by \eqref{eq:pairs} at $i=0$.
Thus no $h$ occurs. Proceed in the order \eqref{eq:complement}.
For a remaining variable $x$ of degree strictly below $t$, let
$z$ be its complementary generator, $E_{t-i}$ or $Y_{r-j}$.
It lies in $\pfr$ and $[z,x]=\kappa_x E_t$ with $\kappa_x\ne0$.
For every later variable $x'$ the degree of $[z,x']$ is greater
than $2t$, so it belongs to $\afr_t$. If $w$ uses only later variables
acting on $v$, then
\[
 (z-\chi(z))x^a w=a\kappa_x c\,x^{a-1}w
 \quad(a>0),
\]
where $\chi$ is extended by zero on odd elements and $a=1$ for odd
$x$. Comparison of PBW coefficients removes $x$.
For odd $r$ this leaves only $v$. For even $r=2m_r$ the last variable
$Y_{m_r}$ has degree $t$ and
\[
 S^{\pfr,\chi}=\KK v\oplus \KK Y_{m_r} v,\qquad
 Y_{m_r}^2v=\tfrac12\binom{2m_r}{m_r}cv\ne0 .
\]
In either case each nonzero homogeneous vector of this space generates
$S$. This proves simplicity. Every simple $\bfr$-module is annihilated
by $\afr_t$ and hence receives a nonzero map from $S$ or $\Pi S$.
The displayed generating spaces also give the assertion about parity.
\end{proof}

\begin{corollary}\label{cor:closed}
If $2\le r\le q-1-p^{n-1}$ and \eqref{eq:pairs} holds, then there is one
simple class up to parity, with superdimension
$\sdpair{q(2p)^{m_r}}{q(2p)^{m_r}}$. The number of isomorphism classes is
one for even $r$ and two for odd $r$.
\end{corollary}
\begin{proof}
Apply Corollary~\ref{th:shift} to Proposition~\ref{prop:polar} and use
\eqref{eq:free}.
\end{proof}

For $r=2,3$, we have $m_r=1$, and both the bracket condition
\eqref{eq:pairs} and the height bound of Corollary~\ref{cor:closed}
hold. The resulting simple Kac modules have dimension $4p^{n+1}$.
There is one type~$\mathrm Q$ class at height two and there are two type~$\mathrm M$
classes exchanged by parity reversal at height three. At both heights $\chi=\eta$ by \eqref{eq:conversion}.
The isomorphism \eqref{eq:indYZ} identifies these Kac modules with
those in Zhou's classification \cite[Theorems~4.1 and~5.1]{Zhou26}.

\subsection{Support in one positive degree}
We now allow zero coefficients in \eqref{eq:pairs}. The coordinate
change \eqref{eq:conversion} can introduce one extra positive
coordinate. To cover a single positive degree in either convention,
assume $2\le r\le q-1$, $t=r-1$, and
\begin{equation}\label{eq:one}
 \mathcal E_n(t)=\{i\in\mathcal E_n\mid pi=t\},\qquad
 \chi_t=c\ne0,\qquad \chi_i=0\quad(i>0,\ i\notin\{t\}\cup\mathcal E_n(t)).
\end{equation}
Both $\chi(h)$ and $\chi(d)$ are arbitrary. The set $\mathcal E_n(t)$ is empty
or a singleton. In the latter case $\mathcal E_n(t)=\{j\}$, and the value of
$\chi_j$ is arbitrary. In particular $\chi_j=0$ gives a single
positive coordinate for $\chi$ and $\chi_j=c^{1/p}$ gives one
for $\eta$. From now through Theorem~\ref{th:uniserial}, $\psi$ is the linear
form supported on $E_t$ alone, with $\psi(E_t)=c$. We use $\psi$
to pair generators, keeping $\chi$ in the power relations.
Write $F_{2i}=E_i$ and $F_{2j-1}=Y_j$, with $F_k=0$ for
$k\notin\{-2,\ldots,2q-3\}$. Count the paired even and odd generators by
\begin{align*}
 e&=\bigl|\{0\le i<t/2\mid \tbinom ri\ne\tbinom r{i+1}\text{ in }\KK\}\bigr|,\\
 o&=\bigl|\{1\le j\le r/2\mid \tbinom rj\ne0\text{ in }\KK\}\bigr|.
\end{align*}
Here $o$ includes the middle odd generator when the character
is nonzero on its square.

\begin{theorem}\label{th:sparse}
Under \eqref{eq:one}, every simple $\B$-module has dimension $p^e2^o$.
If $p\nmid t$, then there is one class up to parity.
If $p\mid t$, then there are $p$ classes up to parity, indexed
by the roots of $\lambda^p-\lambda=\chi(h)^p$.
A class is self-associate precisely when $r$ is even and
$\binom r{r/2}\ne0$ in $\KK$.
\end{theorem}
\begin{proof}
Write $\bfr_{[i]}=\bfr\cap\g_{[i]}$ for the homogeneous components and set
\[
 \mathfrak c=\{x\in\bfr\mid \psi([x,\bfr])=0\},\qquad
 \mathfrak u=\bigoplus_{i>t}\bfr_{[i]},\qquad
 \pfr_\psi=\mathfrak c+\mathfrak u .
\]
The pairing $\psi([x,y])$ can be
nonzero only in complementary degrees adding to $2t$.
Thus $\mathfrak c$ is graded. The super Jacobi identity makes
$\mathfrak c$ a subalgebra and $\mathfrak u$ is an ideal of $\bfr$.
Moreover $\psi([\pfr_\psi,\pfr_\psi])=0$. The even basis powers
preserve $\pfr_\psi$, since
$\psi([x^{[p]},y])=\psi([x,(\ad x)^{p-1}y])$ for even $x\in\mathfrak c$.

On an even line $\KK v$ let all odd generators in $\pfr_\psi$ act by zero,
and each positive $E_i\in\pfr_\psi$ by $\psi(E_i)$. We have
$h\in\pfr_\psi$ exactly when $p\mid t$, in which case put
$hv=\lambda v$. To verify the power relations it remains to exclude
$E_i^{[p]}=-E_t$ for $E_i\in\pfr_\psi$. By \eqref{eq:power}
this would require $i=p^b-1$ and $r=p^{b+1}-p+1$ for $b\ge1$.
Comparing coefficients in
\[
 (1+X)^r=(1+X)\prod_{j=1}^{b}(1+X^{p^j})^{p-1}
\]
gives $\binom ri=0$ and $\binom r{i+1}=-1$ in $\KK$. Hence $E_i$
is paired with $E_{t-i}$, and $2i<t$, so $E_i\notin\pfr_\psi$.
In particular the possible extra generator indexed by $\mathcal E_n(t)$ is
outside $\pfr_\psi$. Thus $\chi_i=\psi(E_i)$ on every positive even
generator in $\pfr_\psi$, and the line satisfies all the reduced
power relations. This also shows that $\psi$ and $\chi$ agree
on $\mathfrak u$.

Induce from this line to $\bfr$, and again denote the generator by
$v$. A PBW complement consists precisely of the $E_i$ and $Y_j$
counted by $e$ and $o$. The dimension is $p^e2^o$. The ideal
$\afr_t$ kills this module. To check simplicity put
\[
 \mathcal W=\{w\mid (z-\psi(z))w=0\text{ for all }z\in\mathfrak u\}.
\]
Every nonzero submodule meets $\mathcal W$, since modulo $\afr_t$ the shifted
generators of $\mathfrak u$ supercommute and are nilpotent.
For each complementary variable $x$ of degree below $t$, its partner
$z$ belongs to $\mathfrak u$. On PBW monomials ordered by degree the
calculation in Proposition~\ref{prop:polar} gives the two identities
\[
 (E_t-c)h^a w=c\big((h-t)^a-h^a\big)w,\qquad
 (z-\psi(z))x^a w=a\psi([z,x])x^{a-1}w\quad(\deg x>0).
\]
Here $w$ involves only later variables. To see the elimination,
write a vector of $\mathcal W$ as $\sum_{a=0}^{\ell_*} x^a w_a$ at the first
remaining variable $x$, with $w_{\ell_*}\ne0$. For $\ell_*>0$ the respective
coefficients at $x^{\ell_*-1}$ are
\[
 -\ell_* tc\,w_{\ell_*}\quad (x=h),\qquad
 \ell_*\psi([z,x])w_{\ell_*}\quad(\deg x>0).
\]
Both are nonzero in their respective cases, since $h$ occurs only
when $p\nmid t$, $\ell_*<p$ and an odd $x$ has $\ell_*=1$. Hence $\ell_*=0$. Thus
\[
 \mathcal W=\begin{cases}
 \KK v\oplus \KK Y_{r/2}v&r\text{ even},\ \binom r{r/2}\ne0,\\
 \KK v&\text{otherwise}.
 \end{cases}
\]
In the first case $Y_{r/2}^2v=\tfrac12\binom r{r/2}cv\ne0$,
so either homogeneous line generates. This proves simplicity.
In the two-line case, for every positive homogeneous
$z\in\pfr_\psi$ we have $[z,Y_{r/2}]\in\mathfrak u$ and
$\psi([z,Y_{r/2}])=0$, by degree and the definition of $\mathfrak c$.
Hence $Y_{r/2}v$ satisfies the same positive inducing relations as $v$.
If $p\mid t$, then the two lines, when present, have the same $h$-weight
because $[h,Y_{r/2}]=(t/2)Y_{r/2}$. Thus $\mathcal W$ distinguishes the $p$
values of $\lambda$ even up to parity. In particular the second
line, when present, defines an isomorphism with the parity reversal,
and a one-dimensional $\mathcal W$ precludes such an isomorphism.
Corollary~\ref{cor:number}
now gives exhaustion in~both~cases.
\end{proof}

\begin{corollary}\label{prop:pheight}
If $r=p^b$ with $1\le b<n$ and \eqref{eq:one} holds, then there is one
simple $\g$-module up to parity, of superdimension $\sdpair{pq}{pq}$.
Its two parity choices are distinct.
\end{corollary}
\begin{proof}
Since $(1+X)^r=1+X^r$, we have $e=1$, $o=0$ and $p\nmid t$.
Now $p^b\le q-1-p^{n-1}$, so apply Corollary~\ref{th:shift}.
\end{proof}

\subsection{Lifting powers of \texorpdfstring{$d$}{d}}
Assume \eqref{eq:one} and
\begin{equation}\label{eq:upper}
 q-q/p\le r\le q-2,\qquad
 b\in\{\delta,p\delta,\ldots,q/p\}.
\end{equation}
We shall test \eqref{eq:solve} at every such $b$. This is essential
when $\delta<q/p$, since failure at $\delta$ alone does not exclude a
lift of larger degree. Here $1\le\nu<b$, so $n\ge2$ and $b\ge p$. In particular,
\[
 t=q-2-\nu\ge q-b-1>3b,\qquad
 2t+2b>2q-3,\qquad t+2b\le 2q-3 .
\]
In the homogeneous basis $(F_i)$, \eqref{eq:negative} gives
\begin{equation}\label{eq:lower}
 [d^b,F_i]=(\ad d)^b F_i=F_{i-2b}\qquad(-2\le i\le 2q-3).
\end{equation}
Let $v$ be the even generator of $S$ in Theorem~\ref{th:sparse}.
By Corollary~\ref{cor:shift} we may set $\xi=\chi(d)=0$ when
solving the lift equations.
In this case $I$ is graded by $\mathbb Z/(2t\mathbb Z)$, with $v$ of degree
zero. Indeed, the relations on the inducing line are homogeneous
modulo $2t$, and $\chi_i\ne0$ at $i>0$ implies $t\mid pi$ by
\eqref{eq:one}. The two terms of $E_i^p-E_i^{[p]}$ have degree $2pi$
when both are nonzero.

\begin{lemma}\label{th:homogeneous}
For an admissible $b$ there is at most one homogeneous even vector
$w$ of degree $-2b\bmod 2t$ with
\begin{equation}\label{eq:highvec}
 w-d^bv\in G_{2b-1},\qquad (y-\psi(y))w=0
 \quad\text{for all }y\in\mathfrak u.
\end{equation}
If \eqref{eq:solve} is solvable at $b$, then such a vector is obtained by
applying the component of degree $-2b$ of the lift to $v$.
\end{lemma}
\begin{proof}
The defining equivariance equations split by degree and $B_b=1$,
so the indicated component retains the leading term. Suppose that
two candidates have nonzero difference $w'$. Since
$\afr_t\subseteq\mathfrak u$ and $\psi(\afr_t)=0$,
Lemma~\ref{lem:digit} gives
\[
 w'\equiv d^j v'\pmod{G_{2j-1}},\qquad
 0\le j<b,\quad \delta\mid j,\quad 0\ne v'\in S_{\ev}.
\]
Taking the leading coefficient of $(y-\psi(y))w'$ in
\eqref{eq:layers} yields
\[
 (y-\psi(y))v'=0\quad(y\in\mathfrak u),\qquad
 v'\in \mathcal W_{\ev}=\KK v .
\]
Thus $-2b\equiv-2j\pmod{2t}$, contradicting $0<b-j\le b<t$.
\end{proof}

For $0\le i\le2t$ put $\gamma_i=\psi([F_{2t-i},F_i])$.
The generator $F_i$ belongs to $\mathfrak c$ exactly when
$\gamma_i=0$. For $t-2b\le i<t$, apply $\ad(d^b)$ to
$[F_{i+2b},F_{2t-i}]=0$ to obtain
\begin{equation}\label{eq:contraction}
 \psi([F_{i+2b},F_{2t-2b-i}])=(-1)^i\gamma_i .
\end{equation}
Set
\begin{equation}\label{eq:W}
\begin{aligned}
 J_b&=\{i\mid t-2b\le i<t,\ \gamma_i\ne0\},&
 \varepsilon_i&=\begin{cases}1&i=t-2b,\\ 1/2&i>t-2b,\end{cases}\\
 W_b&=\sum_{i\in J_b}
    \frac{\varepsilon_i}{\gamma_i}F_iF_{2t-2b-i},&
 \mathcal L_b&=d^b+W_b .
\end{aligned}
\end{equation}
Every factor occurring in $W_b$ has degree in $\{t-2b,\ldots,t\}$.
In particular $\mathcal L_b v$ is homogeneous of degree $-2b\bmod 2t$.

\begin{proposition}\label{prop:explicit}
The vector $\mathcal L_b v$ satisfies \eqref{eq:highvec}.
If $p\nmid t$, then the assignment $v\mapsto \mathcal L_b v$ gives a normalized
endomorphism of $d$-degree $b$. If $p\mid t$, then $E_bW_bv=\omega_bv$
for a scalar $\omega_b$, and
\[
 \eqref{eq:solve}\text{ is solvable at }b
 \quad\Longleftrightarrow\quad\lambda=\omega_b .
\]
When equality holds the endomorphism is again given by $v\mapsto \mathcal L_b v$.
\end{proposition}
\begin{proof}
Take $j>t$ and $i\in J_b$. Put $l=2t-2b-i$ and write
$\delta_{j,k}$ for the Kronecker delta.
Both $[F_j,F_i]$ and $[F_j,F_l]$ lie in $\mathfrak u$, while
$[[F_j,F_i],F_l]$ has degree $j+2t-2b>2t$ and kills $v$.
Consequently
\begin{align}
 (F_j-\psi(F_j))F_iF_l v
 &=\psi([F_j,F_i])F_l v+(-1)^{ij}F_i\psi([F_j,F_l])v\nonumber\\
 &=\gamma_i\big(\delta_{j,2t-i}F_l+\delta_{j,i+2b}F_i\big)v .
 \label{eq:twoatoms}
\end{align}
For the second coefficient we used \eqref{eq:contraction} and
$(-1)^{ij}=(-1)^i$ when $j=i+2b$.

If $t<j<t+2b$, the two possible indices are $2t-j$ and $j-2b$.
By \eqref{eq:contraction}, $\gamma_{2t-j}=(-1)^j\gamma_{j-2b}$,
so both occur precisely when $\gamma_{j-2b}\ne0$.
Each contraction contributes $\tfrac12 F_{j-2b}v$. If the indices
coincide, both Kronecker deltas in \eqref{eq:twoatoms} equal $1$
in the same summand.
If $\gamma_{j-2b}=0$, then $F_{j-2b}\in\mathfrak c$ kills $v$.
At $j=t+2b$ only $i=t-2b$ can contribute. Its contribution is
$F_t v$ if $t-2b\in J_b$. Otherwise \eqref{eq:contraction} gives
$\gamma_t=(-1)^t\gamma_{t-2b}=0$, so $F_t v=0$ as well.
For $j>t+2b$ both sides below vanish since
$t<j-2b<2t$. Summing \eqref{eq:twoatoms} gives
\begin{equation}\label{eq:Wderiv}
 (F_j-\psi(F_j))W_bv=F_{j-2b}v=-[F_j,d^b]v .
\end{equation}
This proves \eqref{eq:highvec}.

It remains to check the inducing relations in $\mathfrak c$.
For $z=F_i\in\mathfrak c$ with $0\le i\le t$, write $zv=\psi_v(z)v$.
By \eqref{eq:lower},
\[
 w_z=(z-\psi_v(z))\mathcal L_b v=-F_{i-2b}v+[z,W_b]v .
\]
The term $F_{i-2b}$ can be nonzero of negative degree only for
$z=E_{b-1}$ or $z=Y_b$, giving $d$ or $u$, respectively.
Neither lies in $\mathfrak c$, since
\[
 r=(q/b-1)b+(b-1-\nu),\qquad
 \binom r{b-1}=0,\quad\binom rb=-1,\quad\binom r{b+1}=-r
 \quad\text{in } \KK .
\]
Thus $w_z\in S$. For $y\in\mathfrak u$, \eqref{eq:highvec} and
$[y,z]\in\mathfrak u$ give
\[
 (y-\psi(y))w_z=[y,z]\mathcal L_b v=\psi([y,z])\mathcal L_b v=0 .
\]
Now $\mathcal W$ has degrees only $0,t\bmod 2t$. It follows that
\[
 w_z\ne0\ \Longrightarrow\ i-2b\equiv0,t\pmod{2t}
 \ \Longrightarrow\ i=2b
\]
because $-t<-2b\le i-2b<t$. The remaining coefficient is
$\gamma_{2b}=c(\binom rb-\binom r{b+1})=ct$.
If $p\nmid t$, then $E_b\notin\mathfrak c$. Otherwise
\[
 w_{E_b}=-hv+E_bW_bv\in \mathcal W_{\ev}=\KK v,\qquad
 w_{E_b}=(\omega_b-\lambda)v .
\]
Since $I$ is induced in stages from the line $\KK v$ of
$\pfr_\psi$, these relations suffice to extend $v\mapsto \mathcal L_b v$.
The leading map is the identity on $S$ by \eqref{eq:layers} and
$S=U(\bfr)v$. Necessity follows \mbox{from Lemma~\ref{th:homogeneous}}.
\end{proof}

\subsection{A digit formula for the length}
Write $t=\sum_{i=0}^{n-1}t_i p^i$ with $0\le t_i<p$. For $p\mid t$
define
\begin{equation}\label{eq:digitweight}
 N(t)=\prod_{i=0}^{n-1}(t_i+1),\qquad
 \lambda_t=
 \begin{cases}
 -1/4&\text{if every }t_i\text{ is even},\\
 0&\text{otherwise}.
 \end{cases}
\end{equation}

\begin{theorem}\label{th:uniserial}
Assume \eqref{eq:one} and $2\le r\le q-2$. Each Kac module
$I=\I(S)$ is uniserial. Its simple quotient $L$ and its length satisfy
\begin{equation}\label{eq:lengths}
 \sdp L=\sdpair{a_S\dim S}{a_S\dim S},\qquad
 \operatorname{len}(I)=q/a_S .
\end{equation}
\begin{enumerate}
\item[\textup{(i)}] If $p\nmid t$, then there is one simple class up to
parity, $\dim S=p^e2^o$ and $a_S=\delta$.
\item[\textup{(ii)}] If $p\mid t$, then there is one simple class up to parity
for each of the $p$ roots of $\lambda^p-\lambda=\chi(h)^p$. We have
\begin{equation}\label{eq:resonance}
 \dim S=(2p)^{N(t)-1},\qquad
 a_S=\begin{cases}
 \delta&\lambda=\lambda_t,\\
 q&\lambda\ne\lambda_t .
 \end{cases}
\end{equation}
In particular the weight $\lambda_t$ occurs exactly when $\chi(h)=0$.
\end{enumerate}
Whenever $a_S<q$, one can choose $\Theta$ so that
$P_{S,\xi}(T)=(T-\xi^{a_S})^{q/a_S}$, where $\xi=\chi(d)$.
\end{theorem}
\begin{proof}
\emph{The paired degrees.}
Use $F_i$ as in \eqref{eq:lower} and put
$\gamma_i=\psi([F_{2t-i},F_i])$ for $0\le i\le2t$ at any height
in the statement. Suppose $p\mid t$ and put
\[
 \mathcal H=\Big\{\sum_i m_i p^i\Bigm| 0\le m_i\le t_i\Big\}.
\]
All $m\in\mathcal H$ are divisible by $p$. Since $t_0=0$,
\[
 (1+X)^r=(1+X)\prod_{i=1}^{n-1}(1+X^{p^i})^{t_i},
 \qquad
 \binom rj\ne0\ \Longleftrightarrow\
 j\in\mathcal H\cup(\mathcal H+1).
\]
For each $m\in\mathcal H$, the two adjacent coefficients at
$m,m+1$ are equal, and different pairs are separated by zeros.
By \eqref{eq:structure} the degrees $i$ with $\gamma_i\ne0$ are
therefore
\begin{equation}\label{eq:groups}
 2m-2,\quad 2m-1,\quad 2m+1,\quad 2m+2
 \qquad(m\in\mathcal H),
\end{equation}
restricted to $0\le i\le2t$. There is no middle term $i=t$,
since $p\mid t$. Removing the two out-of-range entries at each
end leaves $2N(t)-2$ degrees of each parity. Reflection
$i\mapsto2t-i$ gives $e=o=N(t)-1$, proving the dimension formula.

\emph{Evaluation of the obstruction.}
Since $\lambda_t\in\F_p$ for $p\mid t$, the weight $\lambda_t$
occurs exactly when $\chi(h)=0$. If $\delta=q$, then $a_S=q$
for all $S$ by Corollary~\ref{th:shift}. Suppose $\delta<q$, so that
\eqref{eq:upper} applies. Still assuming $p\mid t$, fix
any admissible $b$. Neither endpoint $t-2b,t$ is paired, by
\eqref{eq:groups}. For $i\in J_b$ write
$[E_b,F_i]=g_iF_{i+2b}$ and $l=2t-2b-i$. Then
$t<i+2b<2t$ and $t<l+2b<2t$, so $[E_b,F_l]v=F_{i+2b}v=0$.
Using $E_bv=0$ and \eqref{eq:contraction} we find
\begin{align*}
 E_bF_iF_lv
 &=g_i F_{i+2b}F_l v
   =g_i\psi([F_{i+2b},F_l])v
   =(-1)^i g_i\gamma_i v,\\
 \omega_b&=\tfrac12\sum_{i\in J_b}(-1)^i g_i .
\end{align*}

For a group in \eqref{eq:groups}, write $m=\mu b+\upsilon$,
$0\le \upsilon \le b-p$. The bound on $\upsilon$ follows from $p\mid m$.
The coefficients in \eqref{eq:structure} give
\[
\begin{array}{crrrr}
\toprule
i&2m-2&2m-1&2m+1&2m+2\\ \midrule
 g_i&-(\mu+1)&-(\mu+1)/2&(\mu+1)/2&\mu+1\\
 (-1)^i g_i&-(\mu+1)&(\mu+1)/2&-(\mu+1)/2&\mu+1\\
\bottomrule
\end{array}
\]
Indeed, for $j=0,1,2$ Lucas' formula gives
\[
 \binom{m+b+j}{b}=\mu+1,\qquad
 \binom{m+b+j}{b+1}=j(\mu+1)\quad\text{in }\KK .
\]
Each complete group has signed sum zero. The endpoints $t-2b$ and $t$
and every center $2m$ are multiples of $p>3$.
A group can therefore be cut only at its center.

Write $t=2\mu_0b+\upsilon_0$, where $2\mu_0=q/b-1$ and $\upsilon_0=b-2-\nu$.
Here $0\le \upsilon_0\le b-p$, since $p\mid t$ and $0<\nu<b$.
All digits of $t$ at and above the place $b$ are $p-1$.
A center occurs at the upper endpoint precisely when
$t=2m$ with $m\in\mathcal H$. In that case $m=t-m$,
and subtraction from $t$ uses no borrows. Equivalently,
$2m_i=t_i$ for every $i$. If $\upsilon_0$ is odd, then neither endpoint is a center. For even $\upsilon_0$,
\[
 \frac t2=\mu_0b+\upsilon_0/2,\qquad \frac{t-2b}2=(\mu_0-1)b+\upsilon_0/2 .
\]
Since the upper digits of $t$ are all $p-1$ and $0\le \mu_0-1<\mu_0<q/b$, membership of either half in $\mathcal H$ is equivalent to
the digits of $\upsilon_0/2$ being bounded by those of $\upsilon_0$.
Thus either both partial groups occur or neither occurs. In the
former case the last two entries at the lower end and the first
two at the upper end give
\[
 \omega_b=\tfrac12\big(\mu_0/2-(\mu_0+1)/2\big)=-1/4.
\]
In the latter case $\omega_b=0$. This proves $\omega_b=\lambda_t$
independently of $b$. By Proposition~\ref{prop:explicit} and
\eqref{eq:single}, a matching weight gives $a_S=\delta$ and a
nonmatching weight gives $a_S=q$. When $p\nmid t$, the same
proposition at $b=\delta$ gives $a_S=\delta$ directly.

\emph{The polynomial.}
It remains to treat $a=a_S=\delta<q$. First let $\xi=0$.
Put $\ell=q/a\ge5$, $H_a=d^a$, $W=W_a$ and choose the homogeneous
endomorphism with $\Theta(v)=(H_a+W)v$. Since $\Theta$ is even and
$\g$-linear, $\Theta^\ell(v)=(H_a+W)^\ell v$. For a central
indeterminate $\mathsf X$ the $p$-power $\ell$ gives
\begin{equation}\label{eq:ore}
 (H_a+\mathsf X+W)^\ell-(H_a+\mathsf X)^\ell=(H_a+W)^\ell-H_a^\ell .
\end{equation}
Move $H_a+\mathsf X$ to the left in each word, using
$F_i(H_a+\mathsf X)=(H_a+\mathsf X)F_i-[H_a,F_i]$. The left side becomes
$\sum_{i=0}^{\ell-1}(H_a+\mathsf X)^iR_i$ with $R_i$ independent of $\mathsf X$.
Comparing coefficients downwards from $\mathsf X^{\ell-1}$ gives
$R_i=0$ for $i>0$. A word with $s_W\ge1$ copies of $W$ contributes
to $R_0$ a sum of products
\[
 \prod_{j=1}^{2s_W}(\ad H_a)^{c_j}F_{i_j},
 \qquad \sum_j c_j=\ell-s_W,\qquad
 i_j\ge t-2a\ge(\ell-3)a-1 .
\]
Indeed every occurrence of $H_a+\mathsf X$ must contribute a commutator,
and $\ad H_a$ is a derivation. By \eqref{eq:lower} a nonzero
factor of negative degree requires $c_j\ge(\ell-3)/2$. If $k$ factors have negative degree, then
\[
 k\,\frac{\ell-3}{2}\le\sum_j c_j=\ell-s_W\le\ell-1,
 \qquad k\le\frac{2(\ell-1)}{\ell-3}\le4 .
\]
Each is $u$ or $d=2u^2$, so it raises the filtration index by at
most two. All remaining factors lie in $\bfr$ and preserve the filtration.
As $H_a^\ell=d^q=0$ at $\xi=0$, we obtain
\[
 \Theta^\ell(v)=R_0v\in G_8\subseteq G_{2a-1},\qquad
 \Theta^\ell(S)=U(\bfr)\Theta^\ell(v)\subseteq G_{2a-1}.
\]
Minimality of $a$ forces $\Theta^\ell$ to be scalar. Its degree is
$-2q\bmod 2t$, which is nonzero since $q/2<t<q$. Thus
$\Theta^\ell=0$ and $P_{S,0}=T^\ell$ by Theorem~\ref{th:division}.
Corollary~\ref{cor:shift} gives
\[
 P_{S,\xi}=T^\ell-\xi^q=(T-\xi^a)^\ell .
\]
Now Corollary~\ref{cor:lattice} proves uniseriality and
\eqref{eq:lengths}. The class counts follow from
Theorem~\ref{th:sparse} and Proposition~\ref{prop:separation}.
\end{proof}

\begin{corollary}\label{cor:twoall}
Suppose $n=2$, $p^2-p\le r\le p^2-2$ and \eqref{eq:one} holds.
Write $\operatorname{len}(I)$ for the composition length of $I=\I(S)$.
If $r\ne p^2-p+1$, then there is one simple class up to parity and
\[
 \dim L=2p\cdot p^e2^o,\qquad \operatorname{len}(I)=p .
\]
At $r=p^2-p+1$ there is one class up to parity for each of the
$p$ roots of $\lambda^p-\lambda=\chi(h)^p$, with
\[
 \big(\dim L,\operatorname{len}(I)\big)=
 \begin{cases}
 \big(2p(2p)^{p-1},p\big)&\lambda=-1/4,\\
 \big(2p^2(2p)^{p-1},1\big)&\lambda\ne-1/4 .
 \end{cases}
\]
The exceptional class occurs precisely when $\chi(h)=0$.
\end{corollary}
\begin{proof}
Here $\delta=p$ and $a_S\in\{p,p^2\}$. The only multiple of $p$
in $\{p^2-p-1,\ldots,p^2-3\}$ is $p^2-p$. For $t\ne p^2-p$,
Theorem~\ref{th:uniserial} gives $a_S=p$. For $t=p^2-p$ use
\eqref{eq:resonance} with $t=(p-1)p$, $N(t)=p$. In either case,
\eqref{eq:lengths} gives $\dim L=2a_S\dim S$ and
$\operatorname{len}(I)=p^2/a_S$. Finally $(-1/4)^p=-1/4$.
\end{proof}

\begin{example}\label{ex:125}
Take $p=5$, $n=3$ and $\chi(h)=0$ in \eqref{eq:one}.
Write $S_\lambda$ for the inducing module of weight $\lambda$.
Writing $(t)_5$ for the base-five expansion of $t$, we obtain
from \eqref{eq:digitweight}
\[
\begin{array}{cccccc}
\toprule
r & (t)_5 & \delta & N(t) & \lambda_t &
 \operatorname{len}\I(S_{\lambda_t})\\ \midrule
 116 & 430 & 25 & 20 & 0 & 5\\
 121 & 440 &  5 & 25 & 1 & 25\\
\bottomrule
\end{array}
\]
At $r=121$ the admissible powers are $5$ and $25$. For each of
the four weights $\lambda\ne1$ both lifts fail, so $a_S=125$.
In particular the intermediate value $25$ does not occur.
At $r=116$ only the weight $0$ gives a reducible Kac module.
\end{example}

\subsection{A lift criterion for \texorpdfstring{$n=2$}{n = 2}}
We now drop \eqref{eq:one}. Take $n=2$ and
$p^2-p\le r\le p^2-2$. Here $1\le\nu<p$, so
$\delta=p$ and $a_S$ is either $p$ or $p^2$. The next criterion
reduces the entire lift to a single even operator on $S$.

\begin{proposition}\label{prop:two}
Identify elements of $\bfr$ with their actions on $S$. For the
terms $d,u,1$ of \eqref{eq:solve} write $\Xi_d=\Xi_2/2$,
$\Xi_u=\Xi_1$ and $\Xi_0$, respectively, since $u^2=d/2$. Set
\begin{equation}\label{eq:AC}
 \Xi_d=-E_t^{-1}E_{r-p},\qquad \Xi_u=E_t^{-1}(Y_{r-p}+Y_t \Xi_d),\qquad
 \Psi(v)=d^p v+d\Xi_d v+u\Xi_u v .
\end{equation}
Then $I$ is reducible if and only if there exists an even
$\Xi_0\in\End_{\KK}(S)$ satisfying
\begin{equation}\label{eq:testtwo}
 x\Psi(v)-\Psi(xv)=(\Xi_0 x-x\Xi_0)v
\end{equation}
in $I$ for all $x\in\bfr$ and $v\in S$. Reducibility implies
\begin{equation}\label{eq:twonecessary}
 E_{i-p}S=0\ \text{for }r<i\le q-2,\qquad
 Y_{j-p}S=0\ \text{for }r<j\le q-1.
\end{equation}
In particular, if $r\le q-3$ and $\chi(E_{q-2-p})\ne0$, then every
such $I$ is simple.
\end{proposition}
\begin{proof}
By \eqref{eq:single}, $I$ has a nonzero proper submodule if and only
if a lift at $d^p$ exists.
Write such a lift as
\[
 \phi(v)=d^p v+\sum_{i=0}^{p-1}d^i(v_i+u w_i)
\]
with $v_i,w_i$ depending linearly on $v$. Since $r>p$ and $E_r$
annihilates $S$, $E_r d^pv=-E_{r-p}v$ lies in $S$.
For $1\le i<p$, commutation gives, modulo $G_{2i-3}$,
\begin{align*}
 E_r d^i v_i&\equiv -i d^{i-1}E_tv_i,\\
 E_r d^i u w_i&\equiv -i d^{i-1}(uE_t-\tfrac12Y_t)w_i .
\end{align*}
If $i\ge2$ is the largest remaining index with $(v_i,w_i)\ne(0,0)$,
then the coefficients at $d^{i-1}$ and $d^{i-1}u$ in $E_r\phi(v)=0$ give
\[
 -i\begin{pmatrix}E_t&-Y_t/2\\0&E_t\end{pmatrix}
 \binom{v_i}{w_i}=0 .
\]
The matrix is invertible and $i<p$, a contradiction.
Since $Y_r d^pv=-Y_{r-p}v$ and
\[
 Y_rduw_1=dE_tw_1-Y_tuw_1,\qquad Y_rdv_1=-Y_tv_1,
\]
the coefficient of $d$ in $Y_r\phi(v)=0$ gives $E_tw_1=0$.
Thus $w_1=0$. The remaining constant terms are
\[
 -E_{r-p}v-E_t v_1=0,\qquad
 -Y_{r-p}v-Y_t v_1+E_t w_0=0 .
\]
Thus $\phi=\Psi+\Xi_0$ with $\Xi_0$ even and $\Xi_d,\Xi_u$ as in \eqref{eq:AC}.
Equivariance is precisely \eqref{eq:testtwo}. Conversely that
equation gives a lift and hence reducibility.

For $i>r$ the operators $E_i,E_{i-1},Y_i$ kill $S$, so
$E_i\phi(v)=-E_{i-p}v$. Similarly $Y_j\phi(v)=-Y_{j-p}v$
for $j>r$. This proves \eqref{eq:twonecessary}.
If $r\le q-3$, then we can take $i=q-2$. Since
$p(q-2-p)>q-2$, the operator $E_{q-2-p}$ has $p$th power
$\chi(E_{q-2-p})^p\id_S$, which proves the last assertion.
\end{proof}

\begin{example}\label{ex:25}
For $p=5$ and $n=2$, the generalized restricted simple dimensions
up to parity are $1,49,50,50,50$. At heights $0,1$ there are four
and five classes, respectively, all of dimension $50$.
At heights $2,3,4$, Corollary~\ref{cor:closed} gives respectively
$500,500,5000$. At height $5$ with positive support only at $E_4$
the dimension is $250$ by Corollary~\ref{prop:pheight}.

For arbitrary lower coordinates and $2\le r\le19$ we have
$\delta=25$ and $I$ is simple. At heights $20$
through $23$ the complete alternative for each $S$ is
\[
\begin{array}{cccc}
\toprule
\text{Equation \eqref{eq:testtwo}}& a_S&\deg P_S&
       \dim L(S,\alpha)\\ \midrule
 \text{no solution}&25&1&50\dim S\\
 \text{solvable}&5&5&10\dim S\\
\bottomrule
\end{array}
\]
For $r=20,21,22$, $\chi(E_{18})\ne0$ forces the first row.
At height $21$, formula \eqref{eq:character2} reads
$\chi_4=\eta_4+\eta_{20}^{1/5}$. Thus the two single-coordinate
conditions $\chi_4=0$ and $\eta_4=0$ differ when $\eta_{20}\ne0$.
Both fall under \eqref{eq:one} if all other positive coordinates
except the top one vanish. For that family, Theorems~\ref{th:sparse} and~\ref{th:uniserial} give the following dimensions up to parity.
\[
\begin{array}{cclrrr}
\toprule
 r&(e,o)&\text{weight condition}&\dim S&a_S&\dim L\\ \midrule
 20&(4,2)&\text{all}&2\,500&5&25\,000\\
 21&(4,4)&\lambda=1&10\,000&5&100\,000\\
 21&(4,4)&\lambda\ne1&10\,000&25&500\,000\\
 22&(9,7)&\text{all}&250\,000\,000&5&2\,500\,000\,000\\
 23&(9,9)&\text{all}&1\,000\,000\,000&5&10\,000\,000\,000\\
\bottomrule
\end{array}
\]
In the rows for $r=21$ take one module for each root of
$\lambda^5-\lambda=\chi(h)^5$. Since $-1/4=1$ in $\F_5$,
the second row occurs exactly for $\chi(h)=0$. Then there are four
modules in the third row. For $\chi(h)\ne0$ all five lie in the
third row. Each of the other heights in the table gives one class.
At $r=24$ the next section gives superdimension
$\sdpair{10^{12}}{10^{12}}$ for each simple.
\end{example}

\section{Maximal height and classification}\label{sec:top}

Until Section~\ref{sec:classification} we assume $r=q-1$. Set
\[
 t=q-2,\qquad E=E_t,\qquad y=Y_{q-1},\qquad
 D=(2p)^{(q-1)/2},\qquad c=\chi(E).
\]
By Proposition~\ref{prop:polar} there is a unique simple $\B$-module
$S$ of dimension $D$, and $S\cong\Pi S$.
Write $I=\I(S)$. The ideal in \eqref{eq:tail} is $\KK y$. We have
\begin{equation}\label{eq:ytop}
 y^2=0,\qquad yu+uy=E,\qquad [E,y]=0,\qquad E^p=c^p\ne0 .
\end{equation}

\begin{lemma}\label{lem:generator}
For every finite-dimensional $\A$-module $M$,
\[
 \ker(y|_M)=yM,\qquad
 \B/\ideal{y}\cong\Mat_D(\KK),\qquad
 \dim\Hom_{\A}(I,M)=\frac{\dim M}{2D}.
\]
The module $I$ is a projective generator.
\end{lemma}
\begin{proof}
Using \eqref{eq:ytop}, we have
\[
 yM\subseteq\ker y,\qquad
 v\in\ker y\ \Longrightarrow\ yE^{-1}uv=E^{-1}(E-uy)v=v .
\]
Thus $\ker y=yM$ and $2\dim\ker y=\dim M$. Since $\KK y$ is an ideal
of $\bfr$, $\ker y$ is $\B$-stable. By density and PBW,
\[
 \B/\ideal{y}\twoheadrightarrow\End_{\KK}(S),\qquad
 \dim(\B/\ideal{y})=2p^{q-1}2^{q-2}=D^2=\dim\End_{\KK}(S).
\]
It follows that $\ker y\cong S^{\oplus\dim M/(2D)}$ and
\begin{equation}\label{eq:F}
 \Hom_{\A}(I,M)\cong\Hom_{\B/\ideal{y}}(S,\ker y)
          \cong \KK^{\dim M/(2D)}.
\end{equation}
For a surjection $f:M\to M'$ one has
$f(\ker y)=f(yM)=yM'=\ker(y|_{M'})$. Hence \eqref{eq:F} is exact
in $M$ and $I$ is projective. Setting $N=\sum_{g:I\to M}g(I)$
now gives $\Hom_\A(I,M/N)=0$, whence $M=N$ by \eqref{eq:F}.
\end{proof}

\begin{theorem}\label{th:top}
At $r=q-1$ the unique inducing module satisfies $a_S=1$.
For its polynomial of degree $q$ in \eqref{eq:polynomial},
\begin{equation}\label{eq:matrix}
 \A\cong\Mat_{2D}\big(\KK[T]/\ideal{P_S}\big).
\end{equation}
All simple modules have superdimension $\sdpair{D}{D}$ and are
self-associate. The blocks of $\A$ correspond to the distinct roots
of $P_S$. For a root of multiplicity $e$, the associated block is
Morita equivalent to $\KK[z]/\ideal{z^e}$.
\end{theorem}
\begin{proof}
Lemma~\ref{lem:generator} applied to $M=I$ gives
\[
 \frac{q}{a_S}=\dim\End_{\A}(I)=\frac{2qD}{2D}=q .
\]
Thus $a_S=1$. As $I$ generates the regular module,
$\operatorname{Ann}_\A I=0$. The action therefore gives an injection
\[
 \A\hookrightarrow\End_{C_S}(I)\cong\Mat_{2D}(C_S),
\]
where the last isomorphism follows from \eqref{eq:chainbasis}.
Since $D^2=(2p)^{q-1}$, \eqref{eq:free} gives
\[
 \dim\A=2q p^{q-1}2^q=4qD^2=(2D)^2\dim C_S .
\]
The injection is an isomorphism, proving \eqref{eq:matrix}. The statements on simple modules
follow from Corollary~\ref{cor:lattice} and
Proposition~\ref{prop:separation}. For the block assertion use
the Chinese remainder theorem in the coefficient ring to obtain
\[
 \A\cong\prod_{\alpha}\Mat_{2D}
       \left(\KK[T]/\ideal{(T-\alpha)^{e_\alpha}}\right).
\]
Each factor has local center, so the factors are precisely the blocks.
\end{proof}

\begin{corollary}\label{cor:centers}
Let $U=U(\g)$ and $Z=\KK[Z_{-1},\ldots,Z_{q-2}]$ as in
Section~\ref{sec:powers}. At maximal height,
forgetting the grading gives
\begin{equation}\label{eq:underlying}
 \U(\g)\cong\Mat_D(C_S)\times\Mat_D(C_S),\qquad
 C_S=\KK[T]/\ideal{P_S}.
\end{equation}
For the unreduced algebra, with ranks taken over the fraction field of $Z$,
\begin{equation}\label{eq:ranks}
 \operatorname{rank}_Z\mathrm Z_{\ev}(U)=q,\qquad
 \operatorname{rank}_Z\mathrm Z_{\mathrm{ord}}(U)=2q .
\end{equation}
In particular $Z\subsetneq\mathrm Z_{\ev}(U)$.
\end{corollary}

\begin{proof}
Since $S\cong\Pi S$, the proof of Proposition~\ref{prop:separation}
gives an odd involution $J$ on $I$ commuting with $\U(\g)$ and
$\Theta$. In the identification $\A=\End_{C_S}(I)$ of
Theorem~\ref{th:top}, let $\epsilon$ denote the parity operator.
Then
\[
 J(a+b\epsilon)J^{-1}=a-b\epsilon\quad(a,b\in\U(\g)),\qquad
 \U(\g)=\{F\in\End_{C_S}(I)\mid FJ=JF\}.
\]
As $a_S=1$ and $\dim S=D$, the even part $I_{\ev}$ is free of
rank $D$ over $C_S$. For $I^\pm=\ker(J\mp1)$ the maps
\[
 I_{\ev}\xrightarrow{\cong}I^\pm,\qquad v\longmapsto v\pm Jv
\]
are $C_S$-linear, with inverse projection onto the even part.
The centralizer of $J$ is therefore
$\End_{C_S}(I^+)\times\End_{C_S}(I^-)$, proving \eqref{eq:underlying}.
Conjugation by $\epsilon$ interchanges the factors. Thus
\[
 \mathrm Z_{\mathrm{ord}}(\U(\g))\cong C_S\times C_S,\qquad
 \mathrm Z_{\ev}(\U(\g))\cong\{(c,c)\mid c\in C_S\}.
\]

To pass to $U$, choose a homogeneous basis $\mathcal X$ of $\g$.
For $V=U$ and $V=U_{\ev}$ consider the $Z$-linear maps
\[
 D_V:V\longrightarrow U^{\mathcal X},\qquad
 v\longmapsto(vx-xv)_{x\in\mathcal X}.
\]
The source and target are finite free over $Z$ by PBW. Specializing
the matrices at $Z_{-1}=\chi(d)^q$ and $Z_i=\chi(E_i)^p$ gives
the commutator maps on the corresponding fibers. Every closed
point arises this way since $\KK$ is algebraically closed.
The kernels of the specialized maps have dimensions $2q$ and $q$, respectively, at every
closed point of the dense open set $Z_{q-2}\ne0$ in the prime spectrum $\operatorname{Spec}Z$.
Hence the same nullities hold over the fraction field $\operatorname{Frac}Z$ by the
minor criterion for rank. Localization is exact, so these nullities
are the ranks of $\ker D_U$ and $\ker D_{U_{\ev}}$.
\end{proof}

\subsection{Lifting projective covers}
We lift the matrix algebra in \eqref{eq:matrix} to the local
ring $R_\eta$ of Lemma~\ref{lem:base} and determine the lengths of
the projective covers for the central reduction \eqref{eq:wide}.
Write $\widehat{\A}_\eta=\widehat U_\eta(\g)^\#$,
$R=R_\eta$, $\mathfrak m=\operatorname{Jac}(R)$ and $N=2D$.

\begin{theorem}\label{th:wide}
At maximal height there is a monic $\widehat P\in R[T]$ of degree
$q$ reducing to $P_S$ modulo $\mathfrak m$ such that
\begin{equation}\label{eq:widemat}
 \widehat{\A}_\eta\cong
 \Mat_N\big(R[T]/\ideal{\widehat P}\big).
\end{equation}
Its blocks are indexed by the distinct roots $\alpha$ of $P_S$.
For a root of multiplicity $e_\alpha$ the block is a matrix algebra
over a commutative local $R$-algebra free of rank $e_\alpha$.
The indecomposable projective in that block has composition length
$e_\alpha(q/p)^{q-2}$. Its reduction modulo $\mathfrak m$
is the corresponding summand of the Kac module.
\end{theorem}
\begin{proof}
Set $\widehat{\A}=\widehat{\A}_\eta$ and denote reduction modulo $\mathfrak m$
by a bar. Lemma~\ref{lem:base} and Theorem~\ref{th:top} give
\[
 \overline{\widehat{\A}}=\Mat_N(C_S),\qquad C_S=\KK[T]/\ideal{P_S}.
\]
Lift the first diagonal matrix unit to an idempotent $e\in \widehat{\A}$.
For any lift $x$ put $f(x)=3x^2-2x^3$. Then
$\overline{f(x)}=\bar x$ and, for $k\ge1$,
\[
 x^2-x\in\mathfrak m^k \widehat{\A}
 \ \Longrightarrow\
 f(x)^2-f(x)=(x^2-x)^2(4x^2-4x-3)\in\mathfrak m^{2k}\widehat{\A} .
\]
Nilpotence of $\mathfrak m$ gives the desired idempotent in finitely
many steps. Both $\widehat{\A}e$ and $e\widehat{\A}e$ are direct summands of the free
$R$-module $\widehat{\A}$, hence free over the local ring $R$. Their ranks
are $Nq$ and $q$ by reduction.

Choose $x_j\in e\widehat{\A}$ lifting the matrix units in the first row. The
left $\widehat{\A}$-linear map
\[
 (\widehat{\A}e)^{\oplus N}\longrightarrow \widehat{\A},\qquad
 (b_1e,\ldots,b_Ne)\longmapsto\sum_{j=1}^N b_j e x_j
\]
is an isomorphism modulo $\mathfrak m$, where it assembles the
columns of a matrix. Its determinant over $R$ is therefore a unit.
Writing $\mathrm{op}$ for the opposite algebra, we get
\[
 \widehat{\A}\cong\End_{\widehat{\A}}({}_{\widehat{\A}}\widehat{\A})^{\mathrm{op}}
   \cong\Mat_N\big(\End_{\widehat{\A}}(\widehat{\A}e)^{\mathrm{op}}\big)
   \cong\Mat_N(e\widehat{\A}e).
\]
Choose $\tau\in e\widehat{\A}e$ lifting $T\bmod\ideal{P_S}$. Reduction of
$e,\tau,\ldots,\tau^{q-1}$ gives a basis of $C_S$, so
\[
 e\widehat{\A}e=\bigoplus_{i=0}^{q-1}R\tau^i,\qquad
 \tau^q=\sum_{i=0}^{q-1}r_i\tau^i,\qquad
 \widehat P(T)=T^q-\sum_{i=0}^{q-1}r_iT^i
 \quad(\tau^0=e).
\]
Thus $\widehat P\bmod\mathfrak m=P_S$ and
$R[T]/\ideal{\widehat P}\xrightarrow{\cong}e\widehat{\A}e$ via $T\mapsto\tau$.
In particular the corner is commutative, proving \eqref{eq:widemat}.

The primitive idempotents of $C_S$ lift uniquely through the
nilpotent ideal $\mathfrak m e\widehat{\A}e$. Hence
\[
 e\widehat{\A}e=\prod_\alpha R_\alpha,\quad
 R_\alpha/\mathfrak m R_\alpha\cong \KK[T]/\ideal{(T-\alpha)^{e_\alpha}},
 \quad \operatorname{rank}_R R_\alpha=e_\alpha .
\]
Each $R_\alpha$ is local and is free as an $R$-module, being a
direct summand of $e\widehat{\A}e$.

In the block $\Mat_N(R_\alpha)$ the column module $R_\alpha^N$
is the projective cover of $\KK^N$. Its length is
\[
 \frac{\dim_{\KK} R_\alpha^N}{\dim_{\KK} \KK^N}
 =\dim_{\KK} R_\alpha=e_\alpha Q^{q-2}
\]
by Lemma~\ref{lem:base}. Reducing the column modulo $\mathfrak m$
gives the corresponding column over the local factor of $C_S$,
which is the $\alpha$-summand of $I$ by \eqref{eq:matrix}.
\end{proof}

Assume $n>1$. The ideal $\mathfrak m\widehat{\A}_\eta$ is nonzero and nilpotent,
so $\widehat{\A}_\eta$ is not semisimple even when $P_S$ is square-free.
By \eqref{eq:indYZ}, $I$ has the same submodules under both reductions.
It is projective over $\A$ by Lemma~\ref{lem:generator}. Since $\mathfrak m I=0$
and every projective $\widehat{\A}_\eta$-module is free over $R$, $I$ is not
projective over $\widehat{\A}_\eta$.

For ordinary restricted Lie algebras of Cartan type, Ma \cite{Ma}
studies extensions by passing to a matrix corner at a nonzero
character. Here the central relations give the first radical layer
of the corner at a simple root, and a lower bound at every root.
Here $\operatorname{Ext}^1$ classifies short exact extensions in
the ordinary module category.

\begin{corollary}\label{cor:extensions}
Suppose $r=q-1$. Write $L_\alpha=L(S,\alpha)$ and put
\[
 b_n=\begin{cases}
 0&n=1,\\
 q-3&n=2,\\
 q-2&n\ge3 .
 \end{cases}
\]
For distinct roots there are no extensions between the corresponding
simples in either reduction. At a single root one has
\[
 \dim_{\KK}\operatorname{Ext}^1_{\A}(L_\alpha,L_\alpha)
     =\begin{cases}0&e_\alpha=1,\\1&e_\alpha>1,\end{cases}
 \qquad
 \dim_{\KK}\operatorname{Ext}^1_{\widehat{\A}_\eta}(L_\alpha,L_\alpha)
     \in\begin{cases}\{b_n\}&e_\alpha=1,\\
             \{b_n,b_n+1\}&e_\alpha>1 .
           \end{cases}
\]
In particular, for $n>1$ no indecomposable projective of
$\widehat{\A}_\eta$ is uniserial.
\end{corollary}
\begin{proof}
Different blocks have no extensions between them. For either
local corner $C$ with maximal ideal $\mathfrak r$, Morita equivalence and the exact
sequence $0\to\mathfrak r\to C\to \KK\to0$ give
\[
 \operatorname{Ext}_C^1(\KK,\KK)\cong\Hom_C(\mathfrak r,\KK)
   \cong (\mathfrak r/\mathfrak r^2)^* .
\]
For $C=\KK[z]/\ideal{z^{e_\alpha}}$ this proves the first formula.
For the second, linearize the relations in Lemma~\ref{lem:base}.
Let $V$ have basis $\overline{\mathsf{w}}_i$ for $1\le i\le q-2$,
one symbol for each central generator $\mathsf{w}_i$. Then
\[
 \mathfrak m/\mathfrak m^2\cong
 \begin{cases}
 0&n=1,\\
 V/\KK\overline{\mathsf{w}}_{p^2-p}&n=2,\\
 V&n\ge3,
 \end{cases}
 \qquad\dim_{\KK}(\mathfrak m/\mathfrak m^2)=b_n.
\]
Indeed $Q/p=1$ for $n=2$ and $Q/p\ge p$ for $n\ge3$.
For $\mathfrak q=\ideal{\mathfrak m,T-\alpha}$ put $z=T-\alpha$.
By Theorem~\ref{th:wide} the corner is
$R[T]_{\mathfrak q}/\ideal{\widehat P}$, whence
\begin{align*}
 \widehat P(\alpha+z)&\equiv
 \widehat P(\alpha)+P_S'(\alpha)z\pmod{\mathfrak q^2},\\
 \mathfrak r/\mathfrak r^2
 &\cong\frac{(\mathfrak m/\mathfrak m^2)\oplus \KK\bar z}
 {\KK\big(\overline{\widehat P(\alpha)}+P_S'(\alpha)\bar z\big)} .
\end{align*}
Thus the dimension is $b_n$ when $P_S'(\alpha)\ne0$ and is
$b_n$ or $b_n+1$ otherwise. For $n>1$ the first radical layer of
the projective cover has length at least $b_n>1$.
\end{proof}

\subsection{A one-parameter family}
The linear equations \eqref{eq:solve} at $a=1$ have the form
\[
 \phi(v)=d B_1v+\Xi_0 v+u\Xi_u v,\qquad B_1=E^{(p-1)/2}|_S .
\]
Here $\Xi_0$ is even and $\Xi_u=\Xi_1$ is odd. The first term accounts for the
weight shift because $[h,B_1]=B_1$. The remaining terms are
determined up to adding a scalar to $\Xi_0$.

\begin{corollary}\label{cor:topshift}
Suppose $c=1$ and $\chi(E_i)=0$ for $0\le i<t=q-2$.
Write $\xi=\chi(d)$ and abbreviate $P_{S,\xi}$ to $P_\xi$ for the
unique inducing module $S$. In \eqref{eq:matrix} one can choose the lift so that
\[
 P_{\xi}(T)=T^q-\kappa T^2-\xi^q
\]
with $\kappa$ independent of $\xi$. If $\kappa=0$, then there is one block and its indecomposable projective has length $q$.
If $\kappa\ne0$ and $\xi=0$, then there are $q-1$ blocks, one with
projective length two and the others simple. If $\kappa\ne0$ and
$\xi\ne0$, then $\A$ is split semisimple with $q$ simple classes.
\end{corollary}
\begin{proof}
Start at $\xi=0$. The grading modulo $2t$ respects the power
relations because the only nonzero character entry is at degree
$2t$. Give the inducing vector in Proposition~\ref{prop:polar}
degree zero. The operator $B_1$ has degree zero modulo $2t$.
Take the component of $\phi$ of degree $-2$, which still has the
prescribed leading coefficient. Now $\Theta$ has degree $-2$.
Independence of its first $q$ powers forces $c_j=0$ in
\eqref{eq:polynomial} unless $j\equiv q\pmod t$. As $t=q-2$ and
$q\ge5$, only $j=2$ occurs. Apply \eqref{eq:translate}.
For $\kappa=0$ the polynomial is $(T-\xi)^q$. For $\kappa\ne0$ use
\[
 P_0=T^2(T^{q-2}-\kappa),\qquad P_{\xi}'=-2\kappa T .
\]
The block descriptions follow from Theorem~\ref{th:top}.
\end{proof}

\begin{example}\label{ex:topfive}
Take $p=q=5$, $\chi(E_3)=1$ and
$\chi(h)=\chi(E_1)=\chi(E_2)=0$. We obtain
\begin{equation}\label{eq:five}
 P_{\xi}(T)=T^5-T^2-\xi^5 .
\end{equation}
We compute the coefficient $\kappa$ by PBW reduction.
Use the generator $v$ of $S$ in Proposition~\ref{prop:polar}, so
$E_3v=v$ and $E_2v=Y_3v=Y_4v=0$. Set
\[
 W=E_1^2-Y_1Y_2,\qquad \Theta(v)=(d+W)v .
\]
For $z=E_2,Y_3,E_3,Y_4$ the entries below are the values of
$[z,X]v$ with $X$ given by the column heading.
\[
\begin{array}{crrr}
\toprule
z&d&E_1^2&Y_1Y_2\\ \midrule
 E_2 &-E_1v&E_1v&0\\
 Y_3 &-Y_2v&0&-Y_2v\\
 E_3 &0&0&0\\
 Y_4 &0&0&0\\
\bottomrule
\end{array}
\]
Thus the image satisfies the inducing relations and has the required
leading term, since $B_1v=E_3^2v=v$. Its degree is $-2$ modulo $6$.

To compute $\kappa$ set $\xi=0$ and take the coefficient of $d^2v$
in $(d+W)^5v$. In PBW order $d,u,h,Y_1,E_1,Y_2$, the coefficients
of $d^2v$ for words with $W$ in the specified positions, numbered
from the left, are as follows. Positions are listed lexicographically
within each row.
\[
\renewcommand{\arraystretch}{1.16}
\begin{array}{clc}
\toprule
\text{copies of } W& \text{coefficients in }\F_5&\text{sum}\\ \midrule
 1&4,\ 2,\ 0,\ 0,\ 0&1\\
 2&1,\ 4,\ 2,\ 0,\ 2,\ 1,\ 0,\ 0,\ 0,\ 0&0\\
 3,4,5&\text{all zero}&0\\
\bottomrule
\end{array}
\]
For reproducibility, start each word at $v$ and read from the right.
Replace $d$ by left multiplication by $d$ and $W$ by the difference
of left multiplications by $E_1E_1$ and $Y_1Y_2$. At each step use
$xy=(-1)^{|x||y|}yx+[x,y]$ for inverted pairs with
\eqref{eq:structure}, $Y_i^2=[Y_i,Y_i]/2$, and
$d^5=E_1^5=0$, $h^5=h$. Evaluate the four inducing generators
on the right. For instance,
\[
 Wv=E_1^2v-Y_1Y_2v,\qquad
 [d,W]=hE_1+E_1h-uY_2-Y_1^2.
\]
The term with no $W$ vanishes, and the coefficient of $d^2v$ in
$\Theta^2v$ is $1$. This proves $\kappa=1$ and hence \eqref{eq:five}.
For $\xi=0$, $P_0=T^2(T^3-1)$ has four distinct roots. For $\xi\ne0$,
$P_{\xi}'=-2T$ is relatively prime to $P_{\xi}$, so there are five.
Each simple has superdimension $\sdpair{100}{100}$ in both cases.
\end{example}

\subsection{Classification for \texorpdfstring{$r\ge 2$}{heights at least two}}\label{sec:classification}

We now return to the full range $2\le r\le q-1$.
Recall from Section~\ref{sec:high} that $\delta$ is the smallest
power of $p$ strictly greater than $q-1-r$. We use the polynomial
$P_S$ of \eqref{eq:polynomial}. In part \textup{(iii)} of the theorem, $\#$ denotes
adjoining the parity operator as in Section~\ref{sec:existence}.

\begin{theorem}\label{th:main}
Let $\chi$ be a generalized $p$-character of height
$2\le r\le q-1$, let $S$ be a simple $\U(\bfr)$-module,
and let $I=\I(S)$ be the Kac module induced from $S$.
There exist a power $a_S$ of $p$ satisfying $\delta\mid a_S$ and
$a_S\mid q$, and a monic polynomial $P_S(T)$ of degree $m_S=q/a_S$,
with the following properties.
\begin{enumerate}
\setlength{\itemsep}{8pt plus 1pt minus 2pt}
\item[\textup{(i)}] There is an endomorphism $\Theta$ of $I$ with minimal polynomial
$P_S$ such that
\[
 C_S=\End_{\g}^{\ev}(I)=\KK[\Theta]\cong \KK[T]/\ideal{P_S}.
\]
The module $I$ is free of rank $2a_S\dim S$ over $C_S$. Its graded
$\g$-submodules are precisely $f(\Theta)I$ for the monic divisors
$f$ of $P_S$, with reverse divisibility as the inclusion order.
\item[\textup{(ii)}] Let $S$ run through the simple $\U(\bfr)$-modules
up to isomorphism and $\alpha$ through the distinct roots of $P_S$.
The modules
\[
 L(S,\alpha)=I/(\Theta-\alpha)I,\qquad
 \sdp L(S,\alpha)=\sdpair{a_S\dim S}{a_S\dim S}
\]
give all simple $\U(\g)$-modules without repetition.
The multiplicity of $L(S,\alpha)$ in $I$ is the multiplicity of
$\alpha$ in $P_S$. The $\bfr$-socle of $L(S,\alpha)$ is $S$.
\item[\textup{(iii)}] The module $I$ is simple exactly when $a_S=q$.
If $2\le r\le q-1-p^{n-1}$, then this holds for every $S$.
For $r=q-1$ there is just one $S$, of dimension
$D=(2p)^{(q-1)/2}$, and $a_S=1$. Adjoining the parity operator
to $\U(\g)$ gives the full matrix algebra
\[
 \U(\g)^\#\cong\Mat_{2D}\big(\KK[T]/\ideal{P_S}\big).
\]
\end{enumerate}
\end{theorem}

\begin{proof}
\textup{(i)} Set $s=\dim S$. By Proposition~\ref{prop:first} the
filtration \eqref{eq:fil} satisfies the restriction hypothesis of
Theorem~\ref{th:division}. For $x=u$ and $N=2q$, Lemma~\ref{lem:digit}
and \eqref{eq:chainbasis} give
\[
 \ell_0=2a_S,\qquad \delta\mid a_S\quad\text{and}\quad a_S\mid q,\qquad
 m_S=\dim C_S=2q/\ell_0=q/a_S .
\]
Here $\ell_0=2q$ in the scalar case. In particular $a_S$ is a power
of $p$. With $P_S$ as in \eqref{eq:polynomial}, the triangular basis
and Corollary~\ref{cor:lattice} yield
\[
 C_S\cong\KK[T]/\ideal{P_S},\qquad I\cong C_S^{a_Ss}\oplus\Pi C_S^{a_Ss},
 \qquad f(\Theta)I\subseteq g(\Theta)I\ \Longleftrightarrow\ g\mid f
\]
for monic divisors $f,g$ of $P_S$. These images exhaust the submodules.

\textup{(ii)} Every simple module is a quotient of some $\I(S)$ by
\eqref{eq:surj}. The maximal ideals of $C_S$ give exactly the quotients
$L(S,\alpha)$. By \eqref{eq:divdim} and the local filtration in
Corollary~\ref{cor:lattice},
\[
 \sdp L(S,\alpha)=\sdpair{a_Ss}{a_Ss},\qquad
 [I:L(S,\alpha)]=\operatorname{ord}_\alpha P_S .
\]
Here $[I:L]$ denotes the composition multiplicity of $L$ in $I$.
The $\bfr$-socle recovers $S$ by Proposition~\ref{prop:separation},
and Theorem~\ref{th:division} separates the roots for fixed $S$.

\textup{(iii)} By the lattice correspondence in \textup{(i)} and
algebraic closedness,
\[
 I\text{ simple}
 \ \Longleftrightarrow\ C_S\text{ a field}
 \ \Longleftrightarrow\ \deg P_S=1
 \ \Longleftrightarrow\ a_S=q .
\]
For $r\le q-1-p^{n-1}$ we have $\nu\ge p^{n-1}$, hence
$\delta=q$ and $a_S=q$. For $r=q-1$, Proposition~\ref{prop:polar}
gives the unique $S$ of dimension $D$, and Theorem~\ref{th:top}
gives $a_S=1$ and \eqref{eq:matrix}.
\end{proof}

\subsection{Descent to general fields}\label{sec:ground}

Let $\Bbbk$ be a field of characteristic $p>3$. Use
\eqref{eq:g} over $\Bbbk$ to define $\g_\Bbbk$. The vector-field realization
of Proposition~\ref{prop:contact}, the basis map \eqref{eq:isoYZ} and the PBW basis
are defined over $\Bbbk$. The Kaplansky basis of Proposition~\ref{prop:contact}
is available over $\Bbbk$ when $\F_q\subseteq\Bbbk$.
Although the normalization in \eqref{eq:isoTL} uses $\omega^2=-1/2$,
the contact isomorphism itself is defined over $\Bbbk$ after rescaling.
Let $\sigma_*(x^{(j)})=(-1/2)^j x^{(j)}$. Then $\sigma_*$ is an algebra
automorphism and $\partial\sigma_*=-\tfrac12\sigma_*\partial$.
The three contact brackets in Section~\ref{sec:K} give
\[
 \g_\Bbbk\xrightarrow{\cong}K(1,1;(n))_\Bbbk,\qquad
 a\partial\longmapsto-\sigma_*(a),\qquad \Pi f\longmapsto\sigma_*(f)\zeta .
\]

Let $\chi$ be a $\Bbbk$-rational character of height $r\le1$. Every simple
$U_\chi(\g_\Bbbk)$-module $M$ has $M^{\nfr_\Bbbk}\ne0$, where $\nfr_\Bbbk$ is the positive subalgebra.
Indeed the
augmentation ideal of $U_0(\nfr_\Bbbk)$ is nilpotent by the positive
grading. Up to parity this space contains a simple $\Bbbk[h]$-module
$V_f=\Bbbk[T]/\ideal{f}$ for some irreducible $f\mid T^p-T-\chi(h)^p$,
so $\I(V_f)\twoheadrightarrow M$.
For $r\le0$ we have $T^p-T=\prod_{\lambda\in\F_p}(T-\lambda)$ and
\eqref{eq:PhiYZ} is defined over $\Bbbk$. Scalar extension to an algebraic closure $\overline{\Bbbk}$
gives exactly the modules and maps in Section~\ref{sec:low}.
Hence the simple Kac modules and the two exceptional heads,
$\operatorname{coker}\varphi_0$ and $\Pi\operatorname{im}\varphi_0$ at $\chi=0$,
are absolutely simple over $\Bbbk$. The sequences
\eqref{eq:seq0}--\eqref{eq:seq1} remain nonsplit over $\Bbbk$, since
a splitting would extend to $\overline{\Bbbk}$.

For $r=1$ let $\Bbbk_f$ be the splitting field of $f$ over $\Bbbk$. Separability gives
\[
 \Bbbk_f\otimes_\Bbbk\I(V_f)\cong
 \bigoplus_{\lambda\in \Bbbk_f,\ f(\lambda)=0} Z_{\chi,\Bbbk_f}(\lambda),
 \qquad \dim_\Bbbk\I(V_f)=2q\deg f .
\]
The second subscript on $Z_{\chi,\Bbbk_f}(\lambda)$ indicates the field of
definition. The summands are absolutely simple and pairwise nonisomorphic
by Section~\ref{sec:low}. The Galois group of the splitting field
permutes them transitively. Thus a submodule defined over $\Bbbk$
extends to zero or to the whole sum, proving simplicity.

Over $\Bbbk$, central characters can have nontrivial residue fields. Put $Z_\Bbbk=\Bbbk[Z_{-1},\ldots,Z_{q-2}]$. In general a simple graded module up to isomorphism is determined
by a maximal ideal $\mathfrak m_{\Bbbk}$ of $Z_\Bbbk$ and a simple
Artinian component of
\[
 U_{\mathfrak m_{\Bbbk}}/\operatorname{Jac}(U_{\mathfrak m_{\Bbbk}}),\qquad
 U_{\mathfrak m_{\Bbbk}}=U(\g_\Bbbk)^\#/\mathfrak m_{\Bbbk} U(\g_\Bbbk)^\#,
\]
where $\mathfrak m_{\Bbbk}$ acts through the center. Indeed the
support argument in Section~\ref{sec:existence} gives a unique $\mathfrak m_{\Bbbk}$,
and a component $\Mat_a(\mathbb D)$ over a division algebra $\mathbb D$
gives its column module of $\Bbbk$-dimension $a\dim_\Bbbk\mathbb D$. This parametrization leaves the decomposition of each semisimple
fiber over its residue field to be determined.

\section*{Funding}
\addcontentsline{toc}{section}{Funding and declarations}
This work was supported in part by the National Natural Science
Foundation of China (Grant Nos.~12271085 and 11801121) and the
Natural Science Foundation of Heilongjiang Province
(Grant No.~PL2024A007).

\section*{Data availability}
No datasets were generated or analysed during this study.

\section*{Conflict of interest}
The authors declare no competing interests.

\section*{Declaration of generative AI and AI-assisted technologies in the manuscript preparation process}
The authors used ChatGPT (OpenAI) to revise the exposition, check
normalizations, examples and references, and assist with the arguments
on exceptional weights, filtered induction and centers. The authors
are responsible for the mathematical statements and proofs in
this article.

\phantomsection


\addcontentsline{toc}{section}{References}
\begin{thebibliography}{99}
\normalsize\raggedright
\interlinepenalty=10000
\setlength{\itemsep}{5pt plus 1pt minus 1pt}

\bibitem{BGL} S.~Bouarroudj, P.~Grozman, D.~Leites,
\href{https://doi.org/10.3842/SIGMA.2009.060}{Classification of
finite dimensional modular Lie superalgebras with indecomposable
Cartan matrix},
\emph{SIGMA} \textbf{5} (2009) 060, 63 pp.

\bibitem{CHH} H.~Chang, R.Y.~Hou, J.X.~Hu,
Simple modules over truncated
current Lie algebras of the Witt algebra,
preprint (2026), \href{https://arxiv.org/abs/2604.18369}{arXiv:2604.18369}.

\bibitem{Chen} C.~Chen,
\href{https://doi.org/10.1142/S0219498819500567}{The nilpotent variety of $W(1;n)_p$ is irreducible},
\emph{J.~Algebra Appl.} \textbf{18} (2019) 1950056, 20 pp.

\bibitem{Duan} F.F.~Duan,
\href{https://doi.org/10.5802/jolt.1311}{Representations of the special Lie superalgebra
with $p$-character of height one},
\emph{J.~Lie~Theory} \textbf{33}
(2023) 887--918.

\bibitem{DX} F.F.~Duan, X.~Xie,
\href{https://doi.org/10.1007/s10468-020-09947-z}{Cartan invariants for Witt Lie
superalgebras with $p$-characters of height at most one},
\emph{Algebr. Represent. Theory} \textbf{24} (2021) 287--315.

\bibitem{FN} J.~Feldvoss, D.K.~Nakano,
\href{https://doi.org/10.1006/jabr.1997.7343}{Representation theory of
the Witt algebra},
\emph{J.~Algebra} \textbf{203} (1998) 447--469.

\bibitem{Holmes} R.R.~Holmes,
\href{https://doi.org/10.1006/jabr.2000.8591}{Simple modules with character height at
most one for the restricted Witt algebras},
\emph{J.~Algebra}
\textbf{237} (2001) 446--469.

\bibitem{Kap} I.~Kaplansky,
\href{https://web.osu.cz/~Zusmanovich/files/kaplansky/notes-1982.pdf}{\emph{Notes on Lie algebras and superalgebras}},
unpublished notes, November 1982, \S~III(a), p.~5.

\bibitem{LSY} Y.Y.~Li, B.~Shu, Y.F.~Yao,
\href{https://doi.org/10.1016/j.jalgebra.2024.09.023}{A note on the Loewy lengths
of baby Verma modules for modular Lie algebras},
\emph{J.~Algebra}
\textbf{663} (2025) 913--932.

\bibitem{LWY} W.D.~Liu, S.J.~Wang, J.X.~Yuan,
\href{https://doi.org/10.1002/mana.201600478}{On restricted simple modules
of contact Lie superalgebras of odd type},
\emph{Math. Nachr.}
\textbf{290} (2017) 2934--2947.

\bibitem{Ma} C.~Ma,
Extensions at nonzero $p$-characters for Cartan-type
Lie algebras,
preprint (2026), \href{https://arxiv.org/abs/2611.02683}{arXiv:2611.02683}.

\bibitem{RSYZ} Y.~Ren, B.~Shu, F.L.~Yang, A.~Zhang,
\href{https://doi.org/10.1007/s10114-026-5362-8}{Modular representations of strange classical Lie superalgebras
and the first super Kac--Weisfeiler conjecture},
\emph{Acta Math. Sin. (Engl. Ser.)} \textbf{42} (2026) 2819--2836.

\bibitem{Shu97} B.~Shu,
\href{https://doi.org/10.1006/jabr.1996.7021}{The generalized restricted representations
of graded Lie algebras of Cartan type},
\emph{J.~Algebra}
\textbf{194} (1997) 157--177.

\bibitem{Shu98} B.~Shu,
\href{https://doi.org/10.1006/jabr.1997.7344}{Generalized restricted Lie algebras and
representations of the Zassenhaus algebra},
\emph{J.~Algebra}
\textbf{204} (1998) 549--572.

\bibitem{Shu24} B.~Shu,
\href{https://doi.org/10.4153/S0008439523000966}{Irreducible modules of modular Lie superalgebras
and super version of the first Kac--Weisfeiler conjecture},
\emph{Canad. Math. Bull.} \textbf{67} (2024) 554--573.

\bibitem{Shu26} B.~Shu,
\href{https://doi.org/10.4153/S0008439525100817}{Correction to ``Irreducible modules of modular
Lie superalgebras and super version of the first Kac--Weisfeiler
conjecture''},
\emph{Canad. Math. Bull.} \textbf{69} (2026) 703--704.

\bibitem{SJ} B.~Shu, Z.H.~Jiang,
\href{https://doi.org/10.1080/00927870500243270}{On Cartan invariants and blocks of
Zassenhaus algebras},
\emph{Comm. Algebra} \textbf{33} (2005) 3619--3630.

\bibitem{SZ} B.~Shu, C.W.~Zhang,
\href{https://doi.org/10.1016/j.jalgebra.2010.04.032}{Restricted representations of the
Witt superalgebras},
\emph{J.~Algebra} \textbf{324} (2010) 652--672.

\bibitem{Strade} H.~Strade,
\href{https://doi.org/10.1515/9783110197945}{\emph{Simple Lie Algebras over Fields of Positive Characteristic. I. Structure Theory}},
De Gruyter Expositions in Mathematics, vol.~38, Walter de Gruyter, Berlin, 2004.

\bibitem{TL} L.M.~Tang, W.D.~Liu,
\href{https://doi.org/10.1142/S1005386716000365}{Generators of simple modular Lie
superalgebras},
\emph{Algebra Colloq.} \textbf{23} (2016) 347--360.

\bibitem{WYL} S.J.~Wang, J.X.~Yuan, W.D.~Liu,
\href{https://doi.org/10.1007/s11464-020-0829-x}{Restricted Kac modules for
special contact Lie superalgebras of odd type},
\emph{Front. Math. China}
\textbf{15} (2020) 419--434.

\bibitem{WZ} W.Q.~Wang, L.~Zhao,
\href{https://doi.org/10.1112/plms/pdn057}{Representations of Lie superalgebras in
prime characteristic I},
\emph{Proc.~Lond. Math. Soc.} (3) \textbf{99}
(2009) 145--167.

\bibitem{Yao} Y.F.~Yao,
\href{https://doi.org/10.1016/j.jalgebra.2025.01.020}{Classification of simple modules of the Zassenhaus
superalgebras with $p$-characters of height one},
\emph{J.~Algebra} \textbf{669} (2025) 159--182.

\bibitem{YC} Y.F.~Yao, T.~Chaolu,
\href{https://doi.org/10.1007/s10468-017-9753-5}{On irreducible representations of
the Zassenhaus superalgebras with $p$-characters of height $0$},
\emph{Algebr. Represent. Theory} \textbf{21} (2018) 1395--1409.

\bibitem{YSL} Y.F.~Yao, B.~Shu, Y.Y.~Li,
\href{https://doi.org/10.1016/j.jalgebra.2016.08.007}{Generalized restricted
representations of the Zassenhaus superalgebras},
\emph{J.~Algebra} \textbf{468} (2016) 24--48.

\bibitem{YZ} Y.F.~Yao, Y.L.~Zhou,
\href{https://doi.org/10.1016/j.jalgebra.2026.01.040}{Simple modules of a class of simple
Lie superalgebras in prime characteristic},
\emph{J.~Algebra} \textbf{695} (2026) 103--121.

\bibitem{ZC} J.Y.~Zhang, L.Y.~Chen,
On simple modules of Hamiltonian superalgebras with $p$-characters of height $0$,
\emph{Indag. Math. (N.S.)} (2026),
\href{https://doi.org/10.1016/j.indag.2026.05.006}{doi:10.1016/j.indag.2026.05.006}.

\bibitem{Zhou26} Y.L.~Zhou,
Classification of simple supermodules for the Lie superalgebras
$\mathcal D(n)$ with $p$-characters of heights two and three,
preprint (2026), \href{https://arxiv.org/abs/2612.24752}{arXiv:2612.24752}.
\end{thebibliography}
\end{document}